\documentclass[12pt]{amsart}
\usepackage{amsthm}
\usepackage{amsmath}
\usepackage[mathscr]{eucal}
\usepackage{amssymb,mathtools,microtype,booktabs,tikz}
\usetikzlibrary{arrows.meta}
\usepackage[colorlinks,linkcolor=blue,citecolor=blue, pdfstartview=FitH]{hyperref}
\hypersetup{pdfauthor={Qingtao Chen and Shengmao Zhu},
 pdftitle={Volume conjecture for the Reshetikhin-Turaev invariants of hyperbolic Dehn fillings of the figure-eight sister manifold},
 pdfsubject={Draft for author review. Quantum topology and hyperbolic Dehn filling},
 pdfkeywords={Whitehead link, figure-eight sister, Weeks manifold, Reshetikhin-Turaev invariants}}
\usepackage{bookmark}
\numberwithin{equation}{section}
\numberwithin{figure}{section}
\allowdisplaybreaks[2]
\newcommand{\R}{\mathbb R}
\newcommand{\C}{\mathbb C}
\newcommand{\Z}{\mathbb Z}
\newcommand{\dd}{\mathop{}\!\mathrm d}
\newcommand{\eps}{\varepsilon}
\newcommand{\BW}{\mathcal B}
\DeclareMathOperator{\Vol}{Vol}
\DeclareMathOperator{\TV}{TV}
\DeclareMathOperator{\RT}{RT}
\DeclareMathOperator{\Li}{Li}
\DeclareMathOperator{\re}{Re}
\DeclareMathOperator{\im}{Im}
\DeclareMathOperator{\sgn}{sgn}
\DeclareMathOperator{\tr}{tr}
\DeclareMathOperator{\SL}{SL}
\DeclareMathOperator{\SO}{SO}
\newcommand{\arx}[1]{\href{https://arxiv.org/abs/#1}{arXiv:#1}}
\DeclareMathOperator{\atanh}{arctanh}
\newcommand{\rate}{\mathcal{H}}

\begin{document}

\title[Dehn fillings of the figure-eight sister manifold]{Volume conjecture for the Reshetikhin-Turaev invariants of hyperbolic Dehn fillings of the figure-eight sister manifold}

\author{Qingtao Chen}
\address{Department of Applied Mathematics, Xi'an Jiaotong-Liverpool University,\newline
Suzhou, Jiangsu, 215123, China}
\email{\href{mailto:Qingtao.Chen@xjtlu.edu.cn}{Qingtao.Chen@xjtlu.edu.cn}}
\author{Shengmao Zhu}
\address{Department of Mathematics, Zhejiang Normal University,\newline
Jinhua, Zhejiang, 321004, China}
\email{\href{mailto:szhu@zju.edu.cn}{szhu@zju.edu.cn}}
\date{}

\begin{abstract}
In the Whitehead link presentation we fix the first
surgery coefficient at $-5$. Then we prove the volume conjecture for every closed hyperbolic $3$-manifold obtained by Dehn filling the figure-eight sister manifold, especially for the Weeks manifold.
\end{abstract}

\maketitle
\theoremstyle{plain} \newtheorem{thm}{Theorem}[section] \newtheorem{theorem}[%
thm]{Theorem} \newtheorem{lemma}[thm]{Lemma} \newtheorem{corollary}[thm]{%
Corollary} \newtheorem{proposition}[thm]{Proposition} \newtheorem{conjecture}%
[thm]{Conjecture} \theoremstyle{definition}
\newtheorem{remark}[thm]{Remark}
\newtheorem{remarks}[thm]{Remarks} \newtheorem{definition}[thm]{Definition}
\newtheorem{example}[thm]{Example}
\begingroup
\linespread{0.89}\small
\tableofcontents
\endgroup

\section{Introduction}\label{intro}
Let $W=L_1\cup L_2$ be the Whitehead link. We use the meridian
and preferred longitude of \cite[Figure 3.1 and Remark 1.6]{CZ},
so that $+1$ surgery on $L_1$ gives the figure-eight knot exterior\cite{Thurston78}.
Denote by $W[s_1,s_2]$ the closed manifold obtained by doing
$s_j$ surgery on $L_j$ for $j=1,2$. In this paper we study
\[
                 M=W[-5,-p/q],\qquad p\ge0,\quad (p,q)=1 .
\]
Here $q$ is signed and $q=0$ denotes the meridian. The exterior
of $L_2$ after $-5$ surgery on $L_1$ is the figure-eight sister
manifold~\cite{Thurston78,NR92}. In the notation of \cite{PartIII} the first coefficient
satisfies $(-5+2)^2+4=13<157$, so the large slope theorem of
that paper does not apply.

As in~\cite{CZ,PartIII}, let $r=2N+1$ be odd and put
\[
 R=\frac r2=N+\frac12,\qquad
 t=e^{\frac{4\pi\sqrt{-1}}{r}}=e^{\frac{2\pi\sqrt{-1}}{N+\frac12}} .
\]
We use the normalization $\RT_r(S^3)=2\sin(2\pi/r)/\sqrt r$.
The symmetry of the sister exterior in Section~\ref{slice-geometry}
interchanges $q$ and $p-q$. For this reason the second parameter
in the following theorem is $|p-2q|$.

\newpage
\begin{theorem}\label{slice}
Let $m=|p-2q|$. The manifold $M=W[-5,-p/q]$ is hyperbolic if and
only if $p>0$ and
\begin{equation}\label{slice-range}
                    p\ge5\quad\text{or}\quad m\ge3 .
\end{equation}
For every fixed pair satisfying these conditions there exists a
constant $\mathcal K>0$ such that, as $r$ tends to infinity through
odd integers,
\begin{equation}\label{leading}
 |\RT_r(M)|=\mathcal K
 \exp\left(\frac{r}{4\pi}\Vol(M)\right)(1+o(1)).
\end{equation}
In particular,
\begin{equation}\label{CYlimit}
 \lim_{\substack{r\to\infty\\ r\ {\rm odd}}}
 \frac{2\pi}{r}\log|\TV_r(M,t)|
 =\lim_{\substack{r\to\infty\\ r\ {\rm odd}}}
 \frac{4\pi}{r}\log|\RT_r(M)|=\Vol(M).
\end{equation}
\end{theorem}

\begin{corollary}\label{weeks-cor}
The volume conjecture holds for the Weeks manifold
$W[-5,-5/2]$ and its orientation reverse $W[-5,-5/3]$.
\end{corollary}
\begin{proof}
In the mirror diagram, blowing down the component with framing
$+1$ in the Borromean rings presentation with coefficients
$(1,5,5/2)$ gives the mirror of $W[-5,-5/2]$. This is the usual
surgery description of the Weeks manifold, up to orientation~\cite{Weeks85,NR92}.
For $p=5$ and $q=2$ we have $m=1$. The conclusion follows from
Theorem~\ref{slice} and the symmetry \eqref{slice-symmetry}.
\end{proof}

\begin{remark}
Determining the smallest volumes of closed orientable hyperbolic $3$-manifolds has long been a central theme in low-dimensional topology. Combining Agol's drilling bounds~\cite{Agol2002} and their sharpening with Storm and Thurston via Perelman's Ricci flow~\cite{AgolStormThurston2007} with the Mom-technology classification of one-cusped orientable hyperbolic $3$-manifolds of volume at most $2.848$ by Gabai, Meyerhoff, and Milley~\cite{GabaiMeyerhoffMilley2009}, together with Milley's enumeration of the resulting Dehn filling spaces~\cite{Milley2009}, establishes that the Weeks manifold---of volume approximately $0.942707$---is the unique closed orientable hyperbolic $3$-manifold of smallest volume. Next in the Hodgson--Weeks census~\cite{HodgsonWeeks1994} is the Meyerhoff manifold (volume approximately $0.981369$), arising from $(5,1)$-surgery on the figure-eight knot complement; Chinburg, Friedman, Jones, and Reid~\cite{ChinburgFriedmanJonesReid2001} proved that it has the next-smallest volume among arithmetic hyperbolic $3$-manifolds and is unique at that volume, while its rank among all closed orientable hyperbolic $3$-manifolds remains open. In quantum topology, Ohtsuki~\cite{Ohtsuki2018} obtained the asymptotic expansion of the quantum $\mathrm{SU}(2)$ invariant at $q=\exp(4\pi\sqrt{-1}/N)$, proving the volume conjecture for the Reshetikhin-Turaev invariants of closed hyperbolic integral surgeries on the figure-eight knot, including the Meyerhoff manifold.
\end{remark}

\bigskip

\textbf{Major techniques used in this paper}
The proof combines several standard tools for quantum invariants at roots of
unity with a reduction tailored to the $-5$ filling, extending the volume
conjecture framework of~\cite{Kashaev97,MM01,CY}. In Section~\ref{quantum},
the colored Whitehead link evaluation is expanded via Habiro's cyclotomic
formula~\cite{Habiro,Masbaum03} (normalized as in~\cite{CZ}), and the attached
rational surgery chain is evaluated by negative continued fractions~\cite{Rolfsen90} and Gaussian reciprocity~\cite{Jeffrey92,WY}. The finite sine
transform and Lemma~\ref{half-twist} then convert the double surgery sum into
a triangular sum paired with a one-dimensional kernel, after which Poisson
summation removes the even lattice indices~\cite{Ohtsuki2018,WY}. In
Sections~\ref{slice-saddle} and~\ref{slice-geometry}, the discrete sine
products are interpolated by Faddeev's quantum dilogarithm~\cite{Faddeev95,FKV01,GL11} (with derivative bounds as in~\cite{CZTwistI,CZTwistII}) to produce a two-tetrahedron potential in the
spirit of~\cite{Ohtsuki52,Ohtsuki2018}, whose critical point is located by a
minimax argument and matched with the hyperbolic gluing equations and
Bloch--Wigner volume~\cite{NZ85,Zagier}. Finally,
Section~\ref{slice-analysis} bounds the nonleading Fourier integrals using
residue kernels~\cite{Ohtsuki52,Ohtsuki2018}, piecewise-flat horizontal
contour deformations~\cite{WY}, and integration-by-parts interpolation~\cite{Ohtsuki2018,CZTwistIII}, while Section~\ref{weeks-app} retains both
summation endpoints to handle the two smaller critical values, including the
Weeks manifold.

\bigskip

We follow the method of~\cite{Ohtsuki52,Ohtsuki2018,WY,CZ}. The main point of
Section~\ref{quantum} is the identity $SY=h^{-1}SJ$ for the state
of the first filling. It converts the two surgery sums into a
sum over a triangle and a one-dimensional surgery kernel.
After Poisson summation the terms with even lattice index cancel. The
remaining frequencies are odd, and opposite signs give equal
contributions.

In Section~\ref{slice-saddle} we find the critical point for the
first positive frequency by maximizing in $\re U$ and minimizing
in $\im U$. In Section~\ref{slice-geometry} we compute the peripheral
holonomies of the two tetrahedra and show that the critical value
has real part $\Vol(M)/(2\pi)$. We also determine the nonhyperbolic
fillings by a trace calculation.
Section~\ref{slice-analysis} gives the leading coefficient
\eqref{slice-asymp} when this real part exceeds $0.162$.
Two cases remain, namely $(p,m)=(1,3)$ and $(5,1)$.
In Section~\ref{weeks-app} we retain the endpoints in the finite
sums and lower the error exponent to $0.146$. The two cases then
require different deformations of the first Fourier integral.

\bigskip
\textbf{AI disclosure.} The authors used AI as an assistant tool in the development of the paper (especially for completing certain computations and detailed analysis). All major techniques used here are employed by previous papers of Chen-Zhu, Wong-Yang and Ohtsuki.

\section{Computation of the Reshetikhin--Turaev invariant}\label{quantum}
\subsection{The two surgery coefficients}
As in~\cite{PartIII} we take $t^\alpha=e^{4\pi\sqrt{-1}\alpha/r}$
for all the fractional powers below. Put
\begin{gather*}
 \{j\}=2\sqrt{-1}\sin(\pi j/R),\qquad [j]=\{j\}/\{1\},\\
 \{k\}!=\prod_{j=1}^k\{j\},\qquad P_k=|\{k\}!|,\qquad
 F_k(h)=\prod_{u=-k}^k\{h+u\}.
\end{gather*}
Let $e_0=1$, $e_1=z$, $e_{j+1}=ze_j-e_{j-1}$ in the skein module
of the solid torus with core $z$. The Kirby color for the $\SO(3)$
theory~\cite{BHMV} and the normalization of the closed invariant are
\begin{align*}
 \Omega_r&=\eta_r\sum_{\substack{1\le h<r\\ h\ {\rm odd}}}
                  [h]e_{h-1},\qquad
 \eta_r=\frac{2\sin(2\pi/r)}{\sqrt r},\\
 \RT_r(M)&=\eta_r\langle\Omega_r,\ldots,\Omega_r\rangle_L
                  \langle\Omega_r\rangle_{U_+}^{-\sigma(L)} .
\end{align*}
Here $L$ is an integral surgery presentation, $\sigma(L)$ is the
signature of its linking matrix and $U_+$ is the $+1$-framed unknot.
For the relation between the two closed invariants we use the
normalization of \cite[Section 2]{PartIII},
\begin{equation}\label{tv}
                  \TV_r(M,t)=|\RT_r(M)|^2 .
\end{equation}

Write $I=\{1,3,\ldots,r-2\}$, $s_j=2\sin(2\pi j/r)$ and
$d_j=s_j/s_1$. In the basis indexed by $I$ put
\[
 S_{nj}=\frac{s_{nj}}{\sqrt r},\qquad
 T_{nn}=e^{\pi\sqrt{-1}(n^2-1)/r},\qquad
 h_{nn}=(-1)^{(n-1)/2}e^{\pi\sqrt{-1}(n^2-1)/(2r)}.
\]
Here $T,h$ are diagonal, $h^2=T$ and $S^{\mathsf T}=S=S^{-1}$.
The last equality follows by summing the product of two sines,
using the reflection $j\mapsto r-j$ to complete the sum modulo $r$.
Let $\mathbf e_1$ be the first coordinate vector.

By Habiro's Whitehead link formula~\cite{Habiro,Masbaum03} in~\cite[(3.19)]{CZ} with the
specialization of~\cite[Section 3]{PartIII}, the zero-framed
evaluation in dimensions $u,h\in I$ is
\[
 \mathcal W_{uh}=\frac1{\{1\}}\sum_{K=0}^{N-1}(-1)^Kt^{K(K+3)/4}
 \frac{\{K\}!}{\{2K+1\}!}\,F_K(u)F_K(h).
\]
Indeed, in the generic formula every term with
$N\le K<\min(u,h)$ has two factors $\{r\}$ in the numerator and
only one in the denominator. For $K<N$ the product vanishes if
$K\ge\min(u,r-u,h,r-h)$.

Throughout the quantum calculation we assume $p>0$ and
\eqref{slice-range}. Then $q\ne0$, $q\ne p$ and $m>0$ by
primitivity.
By \eqref{slice-symmetry} we may assume that $m=p-2q>0$.
Take the negative continued fraction~\cite{Rolfsen90}
\[
 \frac qp=b_l-\cfrac1{b_{l-1}-\cfrac1{\ddots-\cfrac1{b_1}}},
 \qquad -\frac pq=0-\frac1{q/p}.
\]
Here $b_1,\ldots,b_{l-1}\ge2$, and for $p=1$ we take $l=1$,
$b_1=q$. Attach the chain $b_l,\ldots,b_1$ to the second component
with framing zero. For odd dimensions the meridian relation
contributes $[uv]/[v]$ for a circle of dimension $u$ about a
strand of dimension $v$. Since $S_{uv}=\eta_r[uv]$, the calculation
of \cite[Section 3]{PartIII} gives
\begin{equation}\label{kirby-phase}
 \begin{aligned}
 v_{-p/q}&=S T^{b_l}S\cdots T^{b_1}S\mathbf e_1,\\
 \RT_r(M)&=\eta_r\langle\Omega_r\rangle_{U_+}^{-\sigma(L)}
        (T^{-5}S\mathbf e_1)^{\mathsf T}\mathcal W v_{-p/q}.
 \end{aligned}
\end{equation}

\subsection{The finite sine transform}\label{shared-transform}
Put $\Delta=\sum_{j\in I}d_j^2T_{jj}$, so
$\eta_r\Delta=\langle\Omega_r\rangle_{U_+}$. We first verify
\begin{equation}\label{STS}
 STS=\eta_r\Delta T^{-1}ST^{-1},\qquad |\eta_r\Delta|=1 .
\end{equation}
Write $\tau=e^{2\pi\sqrt{-1}/r}$ and $c=(r+1)/2$. For odd $j$,
$T_{jj}=\tau^{c(j^2-1)}$. Completing the square gives
\[
 \sum_{j\bmod r}\tau^{cj^2+uj}=\tau^{-cu^2}G,\qquad
 G=\sum_{j\bmod r}\tau^{cj^2}.
\]
Completing the sine sum by reflection as above, we have
\[
 (STS)_{ab}=\frac{G}{r}\tau^{-c}
   \left(\tau^{-c(a-b)^2}-\tau^{-c(a+b)^2}\right)
   =\frac{\sqrt{-1}G}{\sqrt r}\tau^{-c(1+a^2+b^2)}S_{ab}.
\]
Thus $STS$ is proportional to $T^{-1}ST^{-1}$. The $(1,1)$
entries are $\eta_r^2\Delta$ and $\eta_r$, respectively.
Unitarity now proves \eqref{STS}.

For $u\in I$ and $0\le K<N$ we have
\begin{equation}\label{eq:rational-binomial}
 F_K(u)=\sqrt{-1}\sqrt r\sum_{\ell=0}^K(-1)^{K-\ell}
 \frac{\{2K+1\}!}{\{K-\ell\}!\{K+\ell+1\}!}\,S_{u,2\ell+1}.
\end{equation}
Indeed, for $X=t^{u/2}$ expand
$X^{2K+1}\prod_{v=-K}^K(1-X^{-2}t^v)$ by the finite binomial
identity for $t$. The coefficient of $X^{2K+1-2j}$ is
$(-1)^j\{2K+1\}!/(\{j\}!\{2K+1-j\}!)$. Pairing opposite powers
gives \eqref{eq:rational-binomial}.
Insert this identity in the cyclotomic formula for $\mathcal W_{uh}$
and sum over $u\in I$. As $\eta_r/\{1\}=1/(\sqrt{-1}\sqrt r)$, we obtain
for any column $v$
\[
 W_h:=\eta_r(\mathcal W v)_h=\sum_{0\le\ell\le K<N}(-1)^{\ell}t^{K(K+3)/4}
 \frac{\{K\}!\,F_K(h)(Sv)_{2\ell+1}}
      {\{K-\ell\}!\{K+\ell+1\}!}.
\]
Define $Y$ and the real column $J$ by
\[
 Y_n=\bar\Delta^{-1}\sum_{j\in I}d_j T_{jj}^{-5}\mathcal W_{jn},
 \qquad
 J_n=\frac1{s_1}\sum_{l=0}^{\min(n,r-n)-1}
              (-1)^l\prod_{e=-l}^{l}s_{n+e}.
\]
\begin{lemma}\label{half-twist}
The state of the $-5$ filling satisfies
\begin{equation}\label{half-input}
                          SY=h^{-1}SJ .
\end{equation}
\end{lemma}
\begin{proof}
Since $S_{j1}=\eta_r d_j$, we have
\[
 Y=\frac{1}{\eta_r\overline{\Delta}}\,\mathcal W T^{-5}S\mathbf e_1.
\]
We first establish the matrix identity
\[
 S\mathcal W T^{-4}=h^{-1}S\overline{\mathcal W}.
\]

Write $Q=\tau^2=t$ and
\[
 (x;Q)_k=\prod_{j=0}^{k-1}(1-xQ^j),\qquad
 (x_1,\ldots,x_d;Q)_k=\prod_{j=1}^d(x_j;Q)_k .
\]
Extend the second index by $\mathcal W_{u,r-n}=-\mathcal W_{un}$,
in accordance with $F_K(r-n)=-F_K(n)$.
For $n\le N$, \eqref{eq:rational-binomial} expresses the
$(2l+1,n)$ entry of $S\mathcal W$ as a real multiple of
\[
 F=\sum_{K=l}^{n-1} f_K,\qquad
 f_K=\tau^{K(K+3)/2}\frac{\{K\}!\,F_K(n)}
                        {\{K-l\}!\{K+l+1\}!}.
\]
The multiple is $(-1)^l\sqrt{-1}\sqrt r/\{1\}$.
The entry is zero for $n\le l$. Otherwise put
$M=n-l-1$, $a=Q^{n+l+1}$, $b=Q^{l+1}$ and $d=b^2$.
With $j=K-l$, the ratio $f_{K+1}/f_K$ is
\[
 \frac{Q(1-Q^{j-M})(1-aQ^j)(1-bQ^j)}
 {(1-Q^{j+1})(1-dQ^j)}.
\]
Consequently
\[
 \frac{F}{f_l}=\sum_{j=0}^M
 \frac{(Q^{-M},a;Q)_j Q^j}{(Q;Q)_j}
 \frac{(b;Q)_j}{(d;Q)_j},\qquad
 \frac{f_l}{\overline{f_l}}=(-1)^l\tau^{l(l+3)}.
\]
We use two terminating summations~\cite{GR}. For clarity, put
\[
 A_n(b,d)=\sum_{k=0}^n\frac{(Q^{-n},d/b;Q)_k(bQ^n)^k}{(Q,d;Q)_k},
 \qquad B_n(a)=\sum_{k=0}^n\frac{(Q^{-n},a;Q)_k Q^k}{(Q;Q)_k}.
\]
The two Pascal identities for the Gaussian binomial coefficients are
\[
 \genfrac{[}{]}{0pt}{}{n+1}{k}_Q=\genfrac{[}{]}{0pt}{}{n}{k}_Q+Q^{n+1-k}\genfrac{[}{]}{0pt}{}{n}{k-1}_Q
             =Q^k\genfrac{[}{]}{0pt}{}{n}{k}_Q+\genfrac{[}{]}{0pt}{}{n}{k-1}_Q .
\]
Substituting $(Q^{-n};Q)_k/(Q;Q)_k
=(-1)^kQ^{-nk+k(k-1)/2}\genfrac{[}{]}{0pt}{}{n}{k}_Q$ and shifting $k$ by one
in the second terms gives
\begin{align*}
 A_{n+1}(b,d)&=A_n(b,d)-Q^n\frac{b-d}{1-d}A_n(b,Qd),\\
 B_{n+1}(a)&=B_n(a)-Q^{-n}(1-a)B_n(Qa).
\end{align*}
Since $A_0=B_0=1$, induction gives
$A_n(b,d)=(b;Q)_n/(d;Q)_n$ and $B_n(a)=a^n$.
Applying the first identity, we obtain
\[
 \frac{(b;Q)_j}{(d;Q)_j}=
 \sum_{k=0}^j\frac{(Q^{-j},d/b;Q)_k(bQ^j)^k}{(Q,d;Q)_k}.
\]
Interchange the sums and use
$(Q^{-j};Q)_k/(Q;Q)_j=(-1)^kQ^{-jk+k(k-1)/2}/(Q;Q)_{j-k}$.
Putting $v=j-k$ and applying $B_{M-k}(aQ^k)=(aQ^k)^{M-k}$ gives
\[
 \sum_{v=0}^{M-k}\frac{(Q^{k-M},aQ^k;Q)_v Q^v}{(Q;Q)_v}
              =(aQ^k)^{M-k}.
\]
It follows that
\[
 \frac F{f_l}=a^M\sum_{k=0}^M
 \frac{(Q^{-M},a,d/b;Q)_k}{(Q,d;Q)_k}
 (-bQ^M/a)^k Q^{-k(k-1)/2}
 =a^M\overline{F/f_l}.
\]
The last equality follows by inverting each factor, using
$d/b=b$ and $bQ^M/a=Q^{-l-1}$. The identities specialize from
rational functions since all denominator exponents are positive
and at most $n+l<r$. Consequently
$F=(-1)^l \tau^{2(n^2-1)-l(l+1)}\overline F$.
This gives the matrix identity, also for reflected dimensions since
$T_{r-n,r-n}^4=T_{nn}^4$ with the same exponential formula.

We now compute the scalar for the $+1$ surgery. Put $\lambda_l=\tau^{2l+1}+\tau^{-2l-1}$.
Then $\lambda_l-\lambda_j=\{l-j\}\{l+j+1\}$. The same terminating
summation with base $Q^{-1}$, upper parameters $Q^l,Q^{-l-1}$
and lower parameter zero gives
\[
 Q^{-l(l+1)}=\sum_{k=0}^l\frac{(-1)^kQ^{-k(k+3)/4}}{\{k\}!}
                     \prod_{j=0}^{k-1}(\lambda_l-\lambda_j).
\]
The nodes $\lambda_0,\ldots,\lambda_K$ are distinct for $K<N$.
Compare the Newton and Lagrange leading coefficients of the
interpolating polynomial on these nodes. Since
$\prod_{0\le j\le K,\,j\ne l}(\lambda_l-\lambda_j)
=(-1)^{K-l}\{K-l\}!\{K+l+1\}!/\{2l+1\}$, this gives
\[
 Q^{K(K+3)/4}\{K\}!\sum_{l=0}^K
 \frac{(-1)^l\{2l+1\}Q^{-l(l+1)}}{\{K-l\}!\{K+l+1\}!}=1 .
\]
By \eqref{STS}, $STS\mathbf e_1=\eta_r\Delta T^{-1}S\mathbf e_1$.
Taking $v=TS\mathbf e_1$ in the finite transform and using the
preceding sum, we get
\[
 W_j=\frac{\eta_r\Delta}{\sqrt{-1}\sqrt r}
       \sum_{K=0}^{N-1}F_K(j)
     =\eta_r^2\Delta J_j,\qquad
 \mathcal W TS\mathbf e_1=\eta_r\Delta J .
\]
Since $S$ and $J$ are real and $\overline T=T^{-1}$, we obtain
\begin{align*}
 SY&=\frac{1}{\eta_r\overline{\Delta}}S\mathcal W T^{-4}T^{-1}S\mathbf e_1\\
   &=\frac{1}{\eta_r\overline{\Delta}}h^{-1}S
                     \overline{\mathcal W TS\mathbf e_1}
    =h^{-1}SJ .
\end{align*}
This proves \eqref{half-input}.
\end{proof}

\subsection{The triangular summation domain}
For $v_{-5}=T^{-5}S\mathbf e_1$ we have
$\eta_r\mathcal W v_{-5}=\eta_r^2\overline{\Delta}\,Y$.
Taking absolute values in \eqref{kirby-phase} gives
\begin{equation}\label{slice-state}
 \left|\RT_r(W[-5,-p/q])\right|
 =\eta_r\left|Y^{\mathsf T} v_{-p/q}\right|
 =\left|\sum_{n\in I}P(U_n)K_n\right|,
 \quad U_n=\frac nr-\frac12,\quad K=h^{-1}S v_{-p/q}.
\end{equation}
Here $P(U_n)=\eta_r(SJ)_n$. In the last equality we used
$Y^{\mathsf T}v_{-p/q}=(SJ)^{\mathsf T}h^{-1}Sv_{-p/q}$.

The values $P(U_n)$ are the restrictions of an even trigonometric
polynomial on the real line, given by
\begin{equation}\label{slice-triangle}
 P(U)=\sum_{\substack{a,b\ge0,\ a+b\le r-2\\ a+b\ {\rm odd}}}
       g_a g_b\,e^{\pi\sqrt{-1} U(a-b)},\qquad
 g_a=\left(\prod_{j=1}^a s_j\right)^{-1},\quad g_0=1 .
\end{equation}
To prove this, extend the formula for $J_j$
to $1\le j<r$. Then $J_{r-j}=-J_j$, so the sum for $(SJ)_n$ can be taken
over that interval with a factor $1/2$. Put $a=j-l-1$, $b=r-j-l-1$.
These pairs cover the indicated triangle once. For $N=(r-1)/2$ the
identity $\prod_{u=1}^{r-1}s_u=(-1)^N r$ gives
\[
 (-1)^l\prod_{e=-l}^{l}s_{j+e}=(-1)^{N+b+l} r g_a g_b,\qquad
 (-1)^{N+b+l}s_{nj}=2\cos(\pi U_n(a-b)).
\]
The second equality uses $2j=r+a-b$ and odd $n$. Symmetry in $a,b$
now gives \eqref{slice-triangle}.

\subsection{The second filling and its frequencies}
Choose $d\in\Z$ with $qd\equiv-1\bmod p$, taking $d=0$ for $p=1$.
For odd $j$ put
\[
 c_j=\exp\left(\pi\sqrt{-1} R\left(j-\frac{dj^2}{2p}\right)\right).
\]
Put $\beta=m/p$. We claim that there exists a constant $C_r$ of
modulus $2/\sqrt{rp}$ such that
\begin{equation}\label{slice-gauss}
 K_n=C_r\!\sum_{\substack{j\bmod 2p\\j\ {\rm odd}}}
 c_j\sin\frac{\pi(-2U_n-dj)}p\,
 \exp\left\{\pi\sqrt{-1} R\left(-\beta U_n^2+
                         2(1-j/p)U_n\right)\right\}.
\end{equation}
In fact $Sv_{-p/q}=T^{b_l}S\cdots T^{b_1}S\mathbf e_1$.
For $h_l=n$ set
\begin{align*}
 H_{q/p}(n)={}&r^{-l/2}\!
 \sum_{h_1,\ldots,h_{l-1}\bmod r}
 \exp\left(\pi\sqrt{-1}\sum_{\nu=1}^{l} b_\nu(h_\nu^2/r+h_\nu)\right)\\
 &\hspace{22mm}\cdot
 \sin\frac{2\pi h_1}{r}\prod_{\nu=1}^{l-1}
 \sin\frac{2\pi h_\nu h_{\nu+1}}r .
\end{align*}
Since $T_{jj}^{b}=(-1)^bt^{-b/4}
e^{\pi\sqrt{-1}b(j^2/r+j)}$ for odd $j$, reflection in each
internal dimension gives
\[
 (Sv_{-p/q})_n=2\left(\prod_{\nu=1}^l(-1)^{b_\nu}t^{-b_\nu/4}\right)
 H_{q/p}(n).
\]
Apply the odd index reciprocity formula~\cite{Jeffrey92,WY} of~\cite[Section 3]{PartIII}
to $q/p$ with positive denominator $p$. For $a=1-n/R=-2U_n$ it reads
\begin{align*}
 e^{\pi\sqrt{-1}R a}H_{q/p}(n)
 &= C'_r\!\sum_{\substack{j\bmod 2p\\j\ {\rm odd}}}
 c_j\sin\frac{\pi(a-dj)}p
 \exp\left[\pi\sqrt{-1}R\left(\frac{qa^2}{2p}+\frac{ja}p\right)\right],
\end{align*}
where $|C'_r|=1/\sqrt{rp}$. Now
\[
 h_{nn}^{-1}=\exp\left[\pi\sqrt{-1}
 \left(\frac r8-\frac12+\frac1{2r}\right)\right]
 \exp(-\pi\sqrt{-1}R U_n^2).
\]
Since $2q/p-1=-\beta$, we obtain \eqref{slice-gauss}.
Changing $d$ by $p$ only changes the common phase since $j^2\equiv1\bmod 8$~\cite{WY}.
On this mesh the summand is periodic in $j$ modulo $2p$, since
$c_{j+2p}=c_{-j}=-c_j$ and $\exp(-4\pi\sqrt{-1} R U_n)=-1$.

For any smooth even function $g$ compactly supported in $(-1/2,1/2)$ set
\begin{equation}\label{slice-J}
 J_k(g)=\int_{\R} g(U)\sin\frac{\pi(dk-2U)}p\,
 \exp\left\{\pi\sqrt{-1} R\left(-\beta U^2+\frac{2kU}p\right)\right\}\dd U .
\end{equation}
Then
\begin{equation}\label{slice-paired}
\begin{aligned}
 \frac R2\sum_{n\in I}g(U_n)K_n
  &=D_r\!\!\sum_{\substack{k\ge1\\k\ {\rm odd}}} c_{-k}J_k(g),\\
 D_r&=-(\sqrt{-1})^{-r}R^2 C_r,\qquad
 |D_r|=\sqrt{\frac2p}\,R^{3/2}.
\end{aligned}
\end{equation}
Indeed $R U_n\in\Z+1/2-r/4$, and the support permits summation over
the full shifted lattice. For the exponential $\exp(2\pi\sqrt{-1} R vU)$
the Poisson multiplier is $R(-1)^v(\sqrt{-1})^{rv}$, $v\in\Z$.
The resulting linear frequency is $k=p(1+v)-j$. Simultaneously
replacing $(j,v)$ by $(j+2p,v+2)$ preserves the term, as both
$c_j$ and the Poisson multiplier change sign. Under
$(j,v,U)\mapsto(-j,-2-v,-U)$ the frequency changes sign.
Since $c_{-j}=-c_j$ and the sine also changes sign, the relative
factor is $(\sqrt{-1})^{-2r(1+v)}=(-1)^{1+v}$. Hence even $v$ cancel.
These rearrangements are justified by absolute convergence for each $r$.
For odd $v$ choose the unique representative with $v=-1$, so $j=-k$~\cite{Ohtsuki2018,WY}.
Each odd integer $k$ occurs once, and the two signs contribute equally.
This gives \eqref{slice-paired} for every odd $r$, with no coprimality
condition between the level and the filling coefficients.

\section{The potential function and its critical point}\label{slice-saddle}
\subsection{Sine products}\label{interpolation}
Put
\[
 \Lambda(x)=\frac{1}{2\pi}\im\Li_2(e^{2\pi\sqrt{-1} x}),\qquad
 \lambda(z)=\frac{\Li_2(e^{2\pi\sqrt{-1} z})}{2\pi\sqrt{-1}}
               +\frac{\pi\sqrt{-1}}{2}(z^2-z+1/6).
\]
The first formula defines a periodic function with
$\Lambda(x)=\lambda(x)$ on $(0,1)$. The dilogarithm is continued
from the unit disc with cut $[1,\infty)$~\cite{Zagier}. On
$0<\re z<1$ one has $\lambda'=-\log(2\sin\pi z)$ with the logarithm
real on $(0,1)$. Reflection gives $P_sP_{r-1-s}=r$.
Comparison with the integral of $\log|2\sin\pi x|$ gives
$\log P_s=-R\Lambda(s/R)+O(\log R)$, uniformly for
$0\le s\le r-1$, as in the summation estimates of~\cite{PartIII}.

For $\epsilon=1/(2R)$ recall the interpolation lemma in~\cite{Faddeev95,FKV01,GL11}.
The function $\lambda_N$ extends to $-\frac1r<\re z<1+\frac1r$ by
\begin{equation}\label{integral}
 \lambda_N(z)=\int_0^\infty
 \left(\frac{\sinh((2z-1)x)}
 {(N+\frac12)\sinh x\,\sinh\bigl(x/(N+\frac12)\bigr)}
                  -\frac{2z-1}{x}\right)\frac{\dd x}{2x}.
\end{equation}
Then $\lambda_N(1-z)=-\lambda_N(z)$ and
\begin{equation}\label{P}
 \begin{aligned}
 P_s&=\sqrt{N+\tfrac12}\,
  \exp\left[-(N+\tfrac12)\lambda_N\left(\frac{s+\frac12}{N+\frac12}\right)\right]
                &&(0\le s\le N),\\
 \lambda_N(z)&=\lambda(z)+O\big((N+\tfrac12)^{-2}\big).
 \end{aligned}
\end{equation}
The last estimate holds with every fixed number of derivatives on compact
subsets of $0<\re z<1$.
Write $W_R(z)=\exp(R\lambda_N(z))$.
The difference equation and reflection give
\[
 W_R(v)=2\sin\bigl(\pi(v+\epsilon)\bigr)W_R(v+1/R),
 \qquad W_R(1-v)W_R(v)=1
\]
on their common initial strip. The first equation continues $W_R$ to
the left in the form of a product~\cite{CZTwistII,WY}. On compact sets with $-1<\re v<1$,
for every $\eta>0$ and bounded $R$-scaled perturbations,
\begin{equation}\label{sh1}
\begin{aligned}
 |W_R(v+O(R^{-1}))|&\le \exp\{R(\mathcal H(v)+\eta)\},\\
 \mathcal H(u+\sqrt{-1} w)
   &=\sum_{j\ge1}\frac{e^{-2\pi j|w|}\sin(2\pi j u)}{2\pi j^2}
                         +\pi(1/2-u)|w|.
\end{aligned}
\end{equation}
Indeed let $v+d/R$ be in a compact interior substrip and iterate
the difference equation $d$ times. For the upper bound use
$\max\{\log|2\sin\pi z|,-L\}$ in the product Riemann sum. For
fixed $L$ it is continuous on each compact rectangle.
The integral of the truncation error tends uniformly to zero as
$L\to\infty$ by the local bound $C+|\log|z-j||$ at each zero $j$.
The resulting integral in the real direction gives \eqref{sh1},
since $\partial_u\mathcal H(u+\sqrt{-1} w)=-\log|2\sin\pi(u+\sqrt{-1} w)|$.
An arbitrarily small enlargement of the compact set and Cauchy's
inequality give the rate for each fixed derivative~\cite{CZTwistI,CZTwistII}.
We shall also use the Bloch--Wigner dilogarithm~\cite{Zagier}
$\BW(z)=\im\Li_2(z)+\log|z|\arg(1-z)$.

\subsection{Elementary estimates}\label{elementary}
Integrating the logarithm of Euler's product for $\sin\pi z$ gives
\begin{equation}\label{weeks-series}
 \lambda(z)=z(1-\log(2\pi z))+
 \sum_{j\ge1}\frac{\zeta(2j)z^{2j+1}}{j(2j+1)}
 \qquad (|z|<1,\ \re z>0).
\end{equation}
Since $\zeta(2j)<2$, the remainder after $J$ terms is bounded by
\begin{equation}\label{series-bound}
 \frac{2|z|^{2J+3}}{(J+1)(2J+3)(1-|z|^2)} .
\end{equation}
We shall use $J=4$. The four coefficients $\zeta(2j)/\pi^{2j}$
are $1/6,1/90,1/945,1/9450$, respectively, by expansion of
$\pi z\cot\pi z$. Substitution, using
$\Lambda(1-x)=-\Lambda(x)$ for the last row, gives
\[
\begin{array}{ccc}
\toprule
 x&\text{lower bound for }\Lambda(x)&\text{upper bound for }\Lambda(x)\\
\midrule
 0.01&0.03767&0.03768\\
 0.04&0.09527&0.09528\\
 0.075&0.13166&0.13167\\
 0.1&0.14702&0.14703\\
 1/6&0.16153297&0.16153298\\
 0.37&0.086431&0.086434\\
 0.55&-0.034455&-0.034440\\
\bottomrule
\end{array}
\]
For clarity, the decimal endpoints in our estimates are rational
numbers. They may be checked as follows. Use
$3.14159265358979<\pi<3.14159265358980$, obtained by expanding
$16\arctan(1/5)-4\arctan(1/239)$ through degree $23$.
For $u>0$ put $w=(u^{1/4}-1)/(u^{1/4}+1)$ and use
$\log u=8\atanh w$. In computing arguments, first choose the
quadrant, then halve the angle twice by
$\tan(\theta/2)=\tan\theta/(1+\sqrt{1+\tan^2\theta})$ for
$|\theta|<\pi/2$. The reduced arguments have absolute value
less than $1/2$. For either odd series the error after degree $39$
is at most $|w|^{41}/(1-|w|^2)$ before restoring the factor
$8$ or $4$. Square roots can be bounded by squaring rational
endpoints. For the exponential $e^z$
with $|z|\le 2$, the Taylor polynomial of degree $24$ has error
at most $8|z|^{25}/25!$.

\subsection{The critical point equations}
We assume $p>0$ and $m=p-2q>0$ as explained in
Section~\ref{slice-geometry}. Put $\alpha=1/p$, $\beta=m/p$. The phase
suggested by \eqref{slice-triangle} and \eqref{slice-J}~\cite{Ohtsuki52,Ohtsuki2018} is
\begin{equation}\label{slice-phase}
 \Phi_k(x,y,U)=\lambda(x)+\lambda(y)
       +\pi\sqrt{-1}\{U(x-y)+2k\alpha U-\beta U^2\}.
\end{equation}
Here $\lambda$ is the holomorphic function of
Section~\ref{interpolation}. Define
\[
 X(U)=\pi^{-1}\arcsin(e^{\pi\sqrt{-1} U}/2)
\]
using the principal branch. The critical equations for $k=1$ on the
geometric branch are
\begin{equation}\label{slice-crit}
 x=X(U),\qquad y=X(-U),\qquad
                 \beta U-(x-y)/2=\alpha .
\end{equation}
For $U=s+\sqrt{-1} b$, $0<s<1/2$, both $x$ and $y$ have real parts in
$(0,1/2)$. The logarithmic equations follow, since the arguments of
$2\sin\pi x$ and $2\sin\pi y$ are $\pi s$ and $-\pi s$.

\subsection{Existence, uniqueness and a lower bound}
\begin{proposition}\label{slice-sad}
For every primitive pair with $p>0$ satisfying \eqref{slice-range}, after the symmetry
\eqref{slice-symmetry}, there is a unique solution
$(x_*,y_*,U_*)$ of \eqref{slice-crit}, where
$U_*=s_*+\sqrt{-1} B$, $0<s_*<0.385$, $B>0$. Except for
$(p,m)=(5,1),(1,3)$, its rate satisfies
\begin{equation}\label{slice-gap}
      D_*=\re\Phi_1(x_*,y_*,U_*)>0.162>\Lambda(1/6).
\end{equation}
\end{proposition}
\begin{proof}
On $0\le s\le c_*=0.385$, $b\ge0$, use the right limits at $s=0$ and put
\[
 (x-y)/2=-A(s,b)+\sqrt{-1} C(s,b),\qquad
 F(s,b)=\re\Phi_1(X(U),X(-U),U).
\]
The limits are continuous, including at the branch point
$b_c=\log(2)/\pi$ on the left edge. In the open strip,
$X'(U)=\sqrt{-1}\tan(\pi X(U))$, whence
\[
 A_b=C_s=\tfrac12\re(\tan\pi x+\tan\pi y)>0,\quad
 F_s=2\pi(\beta b-C),\qquad F_b=2\pi(A+\beta s-\alpha).
\]
Integrating these identities and passing to the boundary extends the
first derivatives of $F$ continuously to the edges, including the
point $b=b_c$ on $s=0$. It follows that $F$ is strictly concave
in $s$ and, for $0<s<c_*$, strictly convex in $b$. Also $A(s,0)=0$.
As $b\to\infty$, $x\to0$ and
$y=1/2-s-\sqrt{-1} b+o(1)$ for fixed $s$, by the sine equation.

Let $G(b)=\max_{0\le s\le c_*} F(s,b)$. The maximizer $s(b)$ is unique
and continuous. Thus $G'=F_b(s(b),b)$ by taking difference quotients.
At $b=0$ the maximizer is zero and $G'(0)=-2\pi\alpha<0$.
For $p\ge5$, the trial $s=0$ gives $F_b(0,b)\to2\pi(1/4-\alpha)>0$.
For $m\ge3$ take $s=1/m$, where $F_b\to2\pi(1/4-1/(2m))>0$.
Hence $G$ attains its minimum at some $B>0$.

At this minimum $F_b=0$. The maximizer cannot be $s=0$. Indeed
$F_s\le0$ there would imply $\beta B\le C(0,B)$, which vanishes
for $B\le b_c$ and otherwise equals
$\operatorname{arcosh}(e^{\pi B}/2)/(2\pi)<B/2$.
In the latter case $A(0,B)\ge(1/2-\arcsin(1/4)/\pi)/2>1/5$,
contradicting $F_b=0$ if $p\ge5$. For $p<5$ we have
$\beta\ge3/4$, also impossible.

At $s=c_*$ one has $C(s,B)>B/2$. In fact $\im x>0$ and
$y=\eta_y-\sqrt{-1} v$ with $v>0$. Comparing the parts of its sine gives
$\tan(\pi \eta_y)=\cot(\pi s)\tanh(\pi v)$, so $\eta_y<1/2-s<1/6$.
Thus
\[
 \sinh^2(\pi v)=e^{2\pi B}/4-\sin^2(\pi \eta_y)
       >(e^{2\pi B}-1)/4>\sinh^2(\pi B).
\]
Thus $v>B$. A maximum at $c_*$ would imply $F_s\ge0$ and
therefore $\beta>1/2$. For $m\le2$ we have $p\ge5$ and
$\beta\le2/5$, a contradiction. For $m\ge3$ we have
$\beta c_*>\alpha$, whence $F_b>0$. Hence the maximizer is
interior. The equations $F_s=F_b=0$ are precisely \eqref{slice-crit}.
For uniqueness, suppose $(s_*,B)$ is such a saddle. For $b\ne B$,
strict convexity gives $G(b)\ge F(s_*,b)>F(s_*,B)=G(B)$.
The maximizer at $B$ is unique by strict concavity.

For the lower bound use $D_*=\min_b G(b)$.
When $p\ge6$ consider $F(0,b)$. For $b<b_c$, $x,y$ are real and
$\sin\pi x\sin\pi y=1/4$. Thus
$\cos\pi x\cos\pi y\le3/4$ and $A_b(0,b)\ge1/\sqrt3$ by the
arithmetic-geometric mean inequality. Beyond $b_c$ we have $A>1/5$.
Consequently
\[
 D_*\ge\min_b F(0,b)\ge 2\Lambda(1/6)-\pi\sqrt3/p^2>0.171 .
\]
For $m\ge4$, $F(1/m,b)$ increases in $b$.
On the real axis $\re X(s)\le1/6$, hence
$\partial_s\im X(s)=\re\tan(\pi X(s))\le1/\sqrt3$.
Integrating $F_s(s,0)=-2\pi\im X(s)$ gives
\[
 D_*\ge F(1/m,0)\ge2\Lambda(1/6)-\pi/(\sqrt3 m^2)>0.209 .
\]

By primitivity and parity the only additional case needed for
\eqref{slice-gap} is $(p,m)=(5,3)$. Take $s=1/4$. Here
$F_b=2\pi(A-0.05)$. We use the lower bounds
\[
 A(1/4,0.05)>0.013,\quad A(1/4,0.10)>0.027,\quad A(1/4,0.20)>0.05.
\]
To see this, put
\[
 f(r)=\tfrac12\left(\sqrt{1+r^2+\sqrt2 r}-\sqrt{1+r^2-\sqrt2 r}\right).
\]
The distances to the two branch points give
$f(r)=\sin(\re\arcsin(re^{\pi\sqrt{-1}/4}))$. Thus $2\pi A$ is at least
$f(e^{\pi b}/2)-f(e^{-\pi b}/2)$, which at these three values exceeds
$0.089,0.177,0.337$, respectively. These inequalities follow by squaring
with outward bounds on the radicals and the exponential series through
degree twelve with remainder at most $2|z|^{13}/13!$ for $|z|\le0.63$.
Since $A$ increases with $b$, integration gives
\[
 D_*\ge 2\Lambda(1/6)-\frac{\pi}{16\sqrt3}
 -2\pi(0.05^2+0.05\cdot0.037+0.10\cdot0.023)>0.167 .
\]
This proves the proposition.
\end{proof}

\section{The hyperbolic structure and its volume}\label{slice-geometry}
\subsection{The marked punctured torus}\label{marking}
In this section $t$ denotes the time section of the bundle. We
write $t_4$ for the corresponding section of the figure-eight
knot exterior.
For the moment use the mirror diagram, in which the Whitehead
link is obtained by blowing down a $+1$ component of the Borromean
rings. In the commutator diagram, plumb two untwisted annuli along
a square, in opposite balls. The boundary of the resulting
once-punctured torus is one component. Small meridians of the two
bands are the others. Cutting at their disks displays the passages
$a,b,a^{-1},b^{-1}$ in order, joined by the sides of the square.
The surface is disjoint from the surgery circles, so its boundary
framing is still the preferred one after both surgeries.

For an integer $j$ the surgery on a band meridian with coefficient
$j$ produces an annular open book with return a $j$th power of
a right twist. To check the sign, use $D^2\times S^1$ for the
meridian exterior. The circle parameter $s$ and base angle $v$
follow the meridian and longitude of the surgery circle, with period
one. Filling extends the circle fibration over the sphere by the
equatorial transition $s_N=s_S+jv$. The annulus lies above an arc,
which may be taken to run from pole to pole. Sweeping it through the
angles $v$ gives pages with fixed binding. With $u$ increasing
along the arc the return is $(s_N,u)\mapsto(s_N+j\chi(u),u)$,
where $\chi$ increases from zero to one and is constant near each
end. The orientation is $\dd s_N\wedge\dd u\wedge\dd v$.

Plumbing the other band with coefficient one is positive Hopf
stabilization~\cite{Etnyre,FM}. In the plumbing square the old return extends
by the identity across the added band and the Hopf band makes
one right twist about its core~\cite{Etnyre}. Thus the exterior
after $-j$ surgery, up to orientation, has return $f_j=X^jY$,
where the twist curves intersect once. We use the same letters
for their actions on homology,
\[
 X=\begin{pmatrix}1&1\\0&1\end{pmatrix},\qquad
 Y=\begin{pmatrix}1&0\\-1&1\end{pmatrix},\qquad
 M_D=\begin{pmatrix}2&1\\1&1\end{pmatrix}.
\]
For $j=-1$ the two Hopf bands have opposite signs
and give the figure-eight knot. For $j=5$ we obtain the sister.
Put $D=XY^{-1}$ and $E_0=(XY)^3$. Their matrices are $M_D$ and
$-I$, respectively. In the group fixing the boundary pointwise,
the braid relation $XYX=YXY$ gives, with $H=XYX$,
\[
 H^2=E_0,\qquad HX=YH,\qquad HY=XH.
\]
In particular $E_0$ is central in the group generated by $X,Y$.
Keeping the boundary fixed throughout, we obtain
\begin{align*}
 X f_{-1}X^{-1}&=YX^{-1}=D^{-1},\\
 E_0D f_{-1}D^{-1}
    &=X^2YXY^3X^{-1}=HY^4X^{-1}=X^4HX^{-1}=X^5Y=f_5 .
\end{align*}
Thus, after conjugation, the returns are $D^{-1}$ and
$E_0D^{-1}$. We use the inverse return for the bottom-to-top
identification $(x,0)\sim(gx,1)$, with $g=D$ or $E_0^{-1}D$.

Let $\delta$ be the oriented page boundary and $\lambda=-\delta$,
counterclockwise about the puncture. Positive time links the
binding oriented by $\delta$ once. Consequently the slope $-p/q$
in our convention kills $pt+q\delta$ in the mirror diagram, that is,
\begin{equation}\label{slice-slope}
                  p t-q\lambda .
\end{equation}

To specify the section in the linear model, replace the origin of
$\R^2/\Z^2$ by its circle of oriented rays. The twists may be
represented by $(x,y)\mapsto(x+\chi(y),y)$ and
$(x,y)\mapsto(x,y-\chi(x))$, where $\chi$ is zero near $0$ and
$\chi(u+1)=\chi(u)+1$. Interpolate $\chi(u)$ to $u$. On the
circle of rays the resulting maps are induced by
\[
 X_v=\begin{pmatrix}1&v\\0&1\end{pmatrix},\qquad
 Y_v=\begin{pmatrix}1&0\\-v&1\end{pmatrix},\qquad 0\le v\le1 .
\]
For an isotopy $g_v$ of the bottom-to-top identification the map
$(x,v)\mapsto(g_vg_0^{-1}x,v)$ identifies the first mapping
torus with the last. Thus for $D$ the section starting on the ray
$P=(1,0)$ follows $X_vY_v^{-1}P=(1+v^2,v)$ to $v_D=(2,1)$.

For $E_0^{-1}D$ first straighten $D$ and then the factors of
$E_0^{-1}=(Y^{-1}X^{-1})^3$ from right to left.
Each inverse shear turns rays counterclockwise through an angle
less than $\pi/2$ or fixes them. On $P$ the successive images are
\[
 P,\ P,\ (1,1),\ (0,1),\ (0,1),\ -P,\ -P .
\]
The final matrix is $-I$, so continuity gives the same lift by
$+\pi$ on every ray, in particular on $v_D$. This proves in the
common double cover that
\begin{equation}\label{eq:section}
                         2t=2t_4+\lambda .
\end{equation}

\subsection{The symmetry of the second cusp}
Let $M_0=\left(\begin{smallmatrix}1&1\\1&0\end{smallmatrix}\right)$.
Since $M_0^2=M_D$ and $\det M_0=-1$, it induces an orientation
reversing map of the linear bundle. The lift of $M_D$ just chosen
fixes the positive eigenray in the first quadrant. Conjugation by
a lift of $M_0$ preserves this lift of $M_D$, since $M_0$ fixes that
ray as well. It takes the lift by $+\pi$ to the lift by $-\pi$.
Thus
\[
       \lambda\longmapsto-\lambda,\qquad t\longmapsto t-\lambda,
 \qquad pt-q\lambda\longmapsto pt-(p-q)\lambda .
\]
It follows that
\begin{equation}\label{slice-symmetry}
             W[-5,-p/q]\cong -W[-5,-p/(p-q)].
\end{equation}
Both volume and the modulus of the quantum invariant are preserved.
For $p>0$ and $m=|p-2q|>0$ we may thus take
$\beta=(p-2q)/p=m/p>0$.

\subsection{Positive shapes and the critical value}
\begin{proposition}\label{slice-volume}
For a primitive slope with $p>0$ satisfying \eqref{slice-range}, take the saddle of
\eqref{slice-crit} after the reduction \eqref{slice-symmetry}.
Then the filling is hyperbolic and
\[
      \Vol(W[-5,-p/q])=2\pi\re\Phi_1(x_*,y_*,U_*).
\]
\end{proposition}
\begin{proof}
Set $U=\sigma U_*$, $x=X(U)$ and $y=X(-U)$ for $0\le\sigma\le1$,
where $U_*=s_*+\sqrt{-1} B$ with $0<s_*<0.385$ and $B>0$. For $\sigma>0$
the arguments of the principal inverse sines have positive real part
and nonzero imaginary part. Thus $0<\re x,\re y<1/2$ throughout.
Put
\[
 u=e^{2\pi\sqrt{-1} x},\quad v=e^{2\pi\sqrt{-1} y},\quad w=e^{2\pi\sqrt{-1} U},
 \qquad z_1=1-u^{-1},\quad z_2=1-v^{-1}.
\]
These are positive tetrahedra, regular at $\sigma=0$. Their parameters
satisfy
\[
 \frac{z_1^2}{z_1-1}=w,\qquad \frac{z_2^2}{z_2-1}=w^{-1},\qquad
 \frac{z_1-1}{z_1z_2}=e^{-\pi\sqrt{-1}(x-y)} .
\]
We compute the edge and peripheral multipliers in the marking
of Section~\ref{marking}. In the lattice plane of the punctured torus let
\[
 P=(1,0),\quad Q=(0,1),\quad C=P+Q,\quad v_D=P+C,\quad F=v_D+C .
\]
Starting with the edges $P,Q,C$, exchange $Q$ for $v_D$,
then $P$ for $F$. The two tetrahedra attached
in these exchanges have ordered vertices
\begin{equation}\label{eq:quad}
                 (0,P,v_D,C),\qquad (0,v_D,F,C).
\end{equation}
The old diagonal is $13$ and the new one $02$ in each quadrilateral.
The map $\pm M_D$ takes $(P,Q,C)$ to $\pm(v_D,C,F)$, as required by
the bottom-to-top convention in Section~\ref{marking}.

\begin{figure}[ht]
\centering
\begin{tikzpicture}[x=1cm,y=1cm,font=\small,>=Stealth]
 \foreach \offset/\a/\b/\c/\old/\new in {0/P/v_D/C/Q/v_D,6.85/v_D/F/C/P/F}{
 \begin{scope}[shift={(\offset,0)}]
   \coordinate (o) at (0,0);
   \coordinate (a) at (3,0);
   \coordinate (b) at (4.13,1.68);
   \coordinate (cc) at (1.13,1.68);
   \draw (o)--(a)--(b)--(cc)--cycle;
   \draw[densely dashed] (a)--(cc);
   \draw[very thick] (o)--(b);
   \foreach \p/\place/\lab in {o/below left/0,a/below right/\a,b/above right/\b,cc/above left/\c}{
      \draw[fill=white] (\p) circle(1.65pt) node[\place] {$\lab$};}
   \node at (2.065,-0.52) {$\old\longmapsto\new$};
 \end{scope}}
 \draw[->] (4.68,0.84)--(6.25,0.84);
\end{tikzpicture}
\caption{The two diagonal exchanges. The dashed diagonal is below
the solid one. Opposite sides are identified by translation.}
\label{fig:layers}
\end{figure}
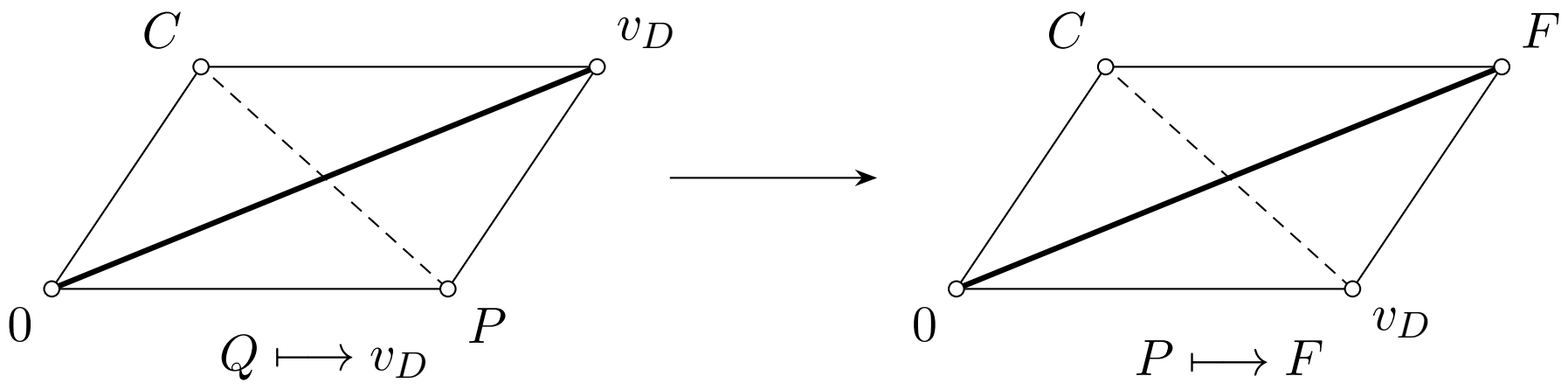

Give the tetrahedra shapes $z_1,z_2$, in the convention that the
ordered vertices develop to $(\infty,0,1,z)$. Both orders have the
same orientation, since $\det(P,C)=\det(v_D,C)=1$ and the height
orders of the diagonals agree. The parameters on $01,23$ are $z$,
and on $02,13$ they are $1/(1-z)$. There are just two edge classes,
$\{P,v_D\}$ and $\{Q,C,F\}$. The product about the first is
\[
               \frac{z_1^2z_2^2}{(1-z_1)(1-z_2)}=1 .
\]
The second product is then one also. Each sum of angles is $2\pi$
at $\sigma=0$ and remains so by continuity. We thus have a hyperbolic
metric, nonsingular in the interior, for either sign of the gluing.

We compute the similarity multipliers on the link of the ideal vertex.
In the initial triangulation the rays at the puncture in their positive
cyclic order are
\[
                      P,\ C,\ Q,\ -P,\ -C,\ -Q .
\]
Write $e_1,\ldots,e_6$ for the consecutive directed sides of their
developed polygonal line, starting from $P$ towards $C$, and
$e_7,\ldots$ for the next circuit. At corner $0$ of the first
tetrahedron the endpoints of $P,v_D,C$ develop to $0,1,z_1$.
Thus $e_1$ splits into $e_1/z_1$ and $(z_1-1)e_1/z_1$.
At corner $1$ the inversion $\zeta\mapsto1/\zeta$ gives the
endpoints of $C,Q,-P$ as $1,1/z_1,0$. Hence
\[
                 e_3/e_2=1/(z_1-1),\qquad e_2+e_3=z_1e_3 .
\]
The opposite corners give the same rules with subscripts increased
by three, since $(02)(13)$ preserves the cross-ratio.

Starting with the ray $v_D$, the intermediate rays are
$v_D,C,-P,-v_D,-C,P$. Their sides are therefore
\[
 (f_1,\ldots,f_6)=
 \left(\frac{z_1-1}{z_1}e_1,\ z_1e_3,\ \frac{e_4}{z_1},\
       \frac{z_1-1}{z_1}e_4,\ z_1e_6,\ \frac{e_7}{z_1}\right).
\]
The second tetrahedron gives $f_3/f_2=f_6/f_5=1/(z_2-1)$.
The final rays are $v_D,F,C,-v_D,-F,-C$. The first three sides are
$f_1/z_2,(z_2-1)f_1/z_2,z_2 f_3$ and the next three have subscripts
increased by three. Since the identification is a similarity for
either sign, we obtain
\[
 \frac{e_2}{e_1}=\frac{e_5}{e_4}=z_2-1,\qquad
 \frac{e_4}{e_1}=\frac{e_7}{e_4}=\frac{z_1^2}{z_1-1}=w .
\]
It follows that $\lambda$ has multiplier $w^2$. For the positive gluing
the multiplier from $P$ to $v_D$ is $(z_1-1)/(z_1z_2)$. For the
negative gluing the endpoint advances half a circuit to $-v_D$,
multiplying this expression by $w$.

We verify the choice of circuit at the complete structure.
Normalize the endpoints of $P,v_D,C$ to $0,1,\zeta$ with
$\zeta=e^{\pi\sqrt{-1}/3}$. Then $e_1=e_3=\zeta$,
$e_2=(\zeta-1)\zeta$ and $e_{j+3}=e_j$. Hence $\lambda$ translates
by $2(e_1+e_2+e_3)=2\sqrt{-1}\sqrt3$. The passage from $P$ to $v_D$ translates
by one. By the choice of lift in Section~\ref{marking} this
is $t_4$. The additional half-circuit from $v_D$ to $-v_D$ gives
the translation $1+\sqrt{-1}\sqrt3$ for $t$, in agreement with
\eqref{eq:section}.

Consequently the logarithms continued from zero~\cite{Ohtsuki2018,WY} are
\begin{equation}\label{slice-periods}
       L_\lambda=4\pi\sqrt{-1} U,\qquad L_t=2\pi\sqrt{-1} U-\pi\sqrt{-1}(x-y).
\end{equation}
At $\sigma=1$, \eqref{slice-crit} gives $pL_t-qL_\lambda=2\pi\sqrt{-1}$.

We now verify that these logarithms give the periods on the lifted
end. For $\sigma>0$ the multiplier of $\lambda$ has nonunit modulus,
so the commuting similarities of the developed link torus have a common
finite fixed point $c_0$. The radial field $\zeta-c_0$ descends to the
torus and can have only zeros of index $+1$, hence has none. The
coordinate $\log(\zeta-c_0)$ induces a complete flat metric by compactness,
and identifies the lifted link with the plane. Its periods tend to zero
as $\sigma\to0^+$, since $c_0$ escapes to infinity in a normalization
fixing one triangle, and the developed generator paths stay bounded.
They are therefore exactly \eqref{slice-periods}. For height $h$ in
upper half-space, $0<|\zeta-c_0|/h<\eps$ describes an unwrapped punctured
tube for small $\eps$, as seen over finitely many representative link
triangles. A complementary period $aL_t-bL_\lambda$ with $pb-qa=\pm1$
has real part of absolute value $4\pi B/p$. The primitive filling period
thus makes one full turn and the complementary period translates along
the axis. Adjoining the axis gives the required smooth solid torus.

Finally the volume is $\BW(z_1)+\BW(z_2)=\BW(u)+\BW(v)$, evaluated at
$\sigma=1$. By the Bloch--Wigner formula~\cite{NZ85,Zagier}
\[
 \BW(e^{2\pi\sqrt{-1} z})=
  2\pi\re\lambda(z)-2\pi\im z\,\arg(2\sin\pi z).
\]
The arguments at $x_*,y_*$ are $\pi s_*,-\pi s_*$. The correction
terms sum to $-2\pi^2s_*\im(x_*-y_*)=2\pi\re(\pi\sqrt{-1}\beta U_*^2)$.
This gives the claimed value by \eqref{slice-phase} and
\eqref{slice-crit}.
\end{proof}

\subsection{The other primitive slopes}
\begin{proposition}\label{slice-exceptions}
For primitive $(p,q)$ with $p\ge0$, the filling is nonhyperbolic if
$p=0$ or if $(p,m)$ is one of
\[
                    (1,1),\quad (2,0),\quad (3,1),\quad (4,2).
\]
These are precisely the primitive cases with $p=0$ or
$1\le p\le4$ and $m\le2$.
\end{proposition}
\begin{proof}
Suppose that the filling is hyperbolic. Pull its holonomy back
to the bundle group~\cite{Porti97}. The image of $\lambda$ cannot be trivial.
Otherwise the fiber image is abelian and normal. If nontrivial,
its nonidentity elements share an axis, which is then invariant
under the whole group. Distance to this axis would be an unbounded
function on a compact quotient. A trivial fiber image would give
a cyclic quotient. Hence $\lambda$ is loxodromic. This excludes
$p=0$.

Use based loops $A,B_1$ in a square with opposite sides identified
and a small disk removed at the center. Follow the southwest radius
from the boundary to the lower left vertex, traverse the bottom
or the left edge in the positive direction, and return along the
radius. Products of paths are read from left to right. Then
$K=[A,B_1]=\lambda$. Horizontal and vertical twists supported near
$y=3/4$ and $x=3/4$ give the automorphisms
\[
 X:(A,B_1)\mapsto(A,B_1 A),\qquad
 Y:(A,B_1)\mapsto(AB_1^{-1},B_1).
\]
Conjugating $D$ by $X^{-1}$ gives $D'=Y^{-1}X$. Direct substitution
gives
\[
 D':(A,B_1)\mapsto(AB_1,B_1AB_1),\qquad
 E_0:(A,B_1)\mapsto(A^{-1}K,K^{-1}B_1^{-1}).
\]
In this basis $t\gamma t^{-1}=E_0^{-1}D'(\gamma)$ for a fiber
loop $\gamma$, by the bottom-to-top identification.

We use the same letters for lifts of the matrices to $\SL_2(\C)$.
The signs of the two conjugation relations can be made positive
by changing the two fiber signs. Indeed the action of the gluing
minus the identity on homology has determinant $5$, hence is
invertible modulo $2$. Put
\[
 L=\frac{I-K^{-1}}{\sqrt{2-\tr K}},\qquad T=tL .
\]
Cayley--Hamilton gives $\det L=1$, $L^2=-K^{-1}$ and
\[
 LA=A^{-1}K L,\qquad LB_1=K^{-1}B_1^{-1}L .
\]
For example, the respective differences before division by the
square root are $(\tr A-\tr(A^{-1}K))I$ and
$(\tr(KB_1)-\tr B_1)K^{-1}$, both zero.
Since $t$ commutes with $K$, it follows that
\[
 T^2=-K^{-1}t^2,\qquad TAT^{-1}=AB_1,\qquad
 TB_1T^{-1}=B_1AB_1 .
\]
Write $a=\tr A$, $b=\tr B_1$, $s=\tr T$. Taking traces gives
$\tr(AB_1)=a$ and $ab=a+b$. Also $B_1^{-1}TB_1=TA$, so
$\tr(TA)=s$. Using
\[
 \tr[G,H]=(\tr G)^2+(\tr H)^2+(\tr GH)^2
              -\tr G\,\tr H\,\tr GH-2
\]
for determinant-one matrices, we have
\[
 b=\tr[T,A]=(2-a)s^2+a^2-2,\qquad
 (2-a)(s^2-a-b-1)=0.
\]
If $a=2$, then $b=2$ and $\tr K=2$, a contradiction. Consequently
\begin{equation}\label{slice-trace}
 \begin{aligned}
 Z&=-\tr(Kt^{-2})=\tr T^2=s^2-2=a+b-1,\\
 Y&=-\tr K=2-2a^2-b^2+a^2b
       =2-(a+b)^2+3(a+b)=4+Z-Z^2.
 \end{aligned}
\end{equation}
For the proposed filling let $-w$ be an eigenvalue of $\lambda$ and
$w/d$ the eigenvalue of $t^2$ on the same line. Squaring the filling
relation removes any lift sign and yields $d^p=w^{p-2q}$.
Thus $Y=w+w^{-1}$ and $Z=d+d^{-1}$.
For $(p,m)=(1,1)$ we obtain $Y=Z$ and $Z=\pm2$.
For $(2,0)$ we have $d^2=1$. For $(3,1)$ the relation
$Y=Z^3-3Z$ gives $(Z^2-4)(Z+1)=0$.
For $(4,2)$ we have $Y=\pm(Z^2-2)$, giving
$Z\in\{2,-3/2,-2\}$. In each case $Y\in[-2,2]$, impossible for a
loxodromic element.
\end{proof}

\section{Asymptotics for the first Fourier coefficient}\label{slice-analysis}
It remains to evaluate the integrals \eqref{slice-J}. In this
calculation a rate bound $b$ means a bound
$O(R^C\exp(Rb))$ for some fixed $C$. We first assume
\eqref{slice-gap}. This allows us to keep the contours strictly
inside the strip of holomorphy. We treat the two smaller critical
values in Section~\ref{weeks-app}.

\subsection{Three rectangles and a frequency estimate}
Fix $0<\delta<1/12$ sufficiently small and let
$J=[\delta,1/2-\delta]$. Require $J$ to contain $\re x_*,\re y_*$
in its interior and $\max_{\partial J}\Lambda<10^{-4}$. Shrink
$\delta$ further if necessary so that the same bound holds on the omitted
parts of $[0,1/2]$. In \eqref{slice-triangle} write
$x=(a+1/2)/R$, $y=(b+1/2)/R$. The rate of a term at real $U$ is bounded
by $\Lambda(x)+\Lambda(y)$ with polynomial loss by Section~\ref{interpolation}.
This periodic function of one variable is positive only in
$(0,1/2)\bmod 1$. Thus, at rate less than $0.162$, we may discard
everything except
\[
                  J\times J,\qquad (1+J)\times J,\qquad J\times(1+J).
\]
Indeed $\Lambda(1/6)<0.1616$, and these rectangles satisfy the triangle
constraint for large $R$. Both coordinates cannot be shifted at once.
Retain the parity requirement in all three.

For $W_R(z)=\exp(R\lambda_N(z))$, the product formula \eqref{P} gives the exact formulas
\[
 g_a=R^{-1/2}W_R(x)\quad(x\in J),\qquad
 g_a=\frac{(-1)^{a-N}}{2\sqrt R}W_R(x-1)\quad(x-1\in J).
\]
For the second equality start with $g_N=1/\sqrt r$ and
$W_R(0)=\sqrt2$. Apply the difference equation following
\eqref{P} at the points $(j-1/2)/R$. The two meshes in $J$ have
$Rz\in\Z+1/2$ and $Rz\in\Z$, respectively.

To separate the frequencies put
$H_0(\xi,v)=\re\lambda(\xi+\sqrt{-1} v)$ for $0<\xi<1/2$.
This function is even and strictly convex in $v$ and strictly
concave in $\xi$, since
\[
 \partial_v^2 H_0=-\partial_{\xi}^2H_0
     =\pi\re\cot(\pi(\xi+\sqrt{-1} v))>0 .
\]
Set $b_0=\operatorname{arsinh}(1/2)/\pi$. Then
\[
 \partial_{\xi}H_0(\xi,b_0)
   =-\log|2\sin(\pi(\xi+\sqrt{-1} b_0))|\le0,\qquad
 H_0(0,b_0)=\pi b_0/2 .
\]
The value at zero follows by integrating the argument of $2\sin\pi z$
on the imaginary axis. Consequently, for either mesh and $|\gamma|\le1$,
the sum of $W_R(z)\exp(\pi\sqrt{-1} R\gamma z)$ over $z\in J$ has rate at most
\begin{equation}\label{mesh-rate}
 \min\{\Lambda(1/6),\ \max(10^{-4},\pi b_0(1/2-|\gamma|))\}.
\end{equation}
For $|\gamma|\le0.39$ this sum also equals
\begin{equation}\label{mesh-integral}
 R F_R(\gamma)+O(R^Ce^{0.0001R}),\qquad
 F_R(\gamma)=\int_J W_R(z)e^{\pi\sqrt{-1} R\gamma z}\dd z.
\end{equation}
To verify both statements place the ends midway between adjacent mesh
points, changing each endpoint by at most $1/R$. For shift $\rho=0,1/2$
integrate clockwise on the rectangle of heights $\pm b_0$ with kernel
\[
 \frac{R W_R(z)\exp(\pi\sqrt{-1} R\gamma z)}{1-\exp(2\pi\sqrt{-1}(Rz-\rho))}.
\]
The integral equals the sum by residues~\cite{Ohtsuki52,Ohtsuki2018}. For $\gamma\ge0$ the effective
decay frequencies on the upper and lower halves are $\gamma$ and
$2-\gamma$. This also holds on the vertical ends by the midpoint choice.
On each horizontal side use the bound on $H_0(\xi,b_0)$, and on each
vertical side use convexity between zero and the extreme height.
The real bound gives the first alternative in \eqref{mesh-rate}.
Negative frequencies follow by conjugation. For \eqref{mesh-integral}
subtract the integrand without the denominator on the upper path,
including its vertical ends. The subtracted path integrates to the real
integral times $R$, with endpoint error of the displayed size. The
remaining frequencies are $2+\gamma$ and $2-\gamma$, both at least
$1.61$. This proves \eqref{mesh-integral} using the product formula \eqref{P}.
The bound in \eqref{mesh-rate} applies to the integral $F_R$ itself
by the same translation without the kernel.

Insert $(1-(-1)^{a+b})/2$ to impose parity. Frequencies may be reduced
modulo two up to a constant phase. In the first rectangle the two absolute
frequencies are either both $|U|$ or both $1-|U|$. In the shifted
rectangles they are $|U|,1-|U|$ in some order, because exactly one
factor carries the additional alternating sign. For $|U|\le1/2$ a
frequency $1-|U|$ costs at most $10^{-4}$ by \eqref{mesh-rate}.
When $|U|\ge0.385$ both frequencies cost less than $0.056$ each.
Thus, for a smooth even $\chi$ supported in $(-0.39,0.39)$ and equal
to one on $[-0.385,0.385]$, the uniform approximation is
\begin{equation}\label{slice-approx}
 P(U)=\tfrac R2\,g(U)+O(R^Ce^{0.162R}),
 \qquad g(U)=\chi(U)F_R(U)F_R(-U).
\end{equation}
The factor $R/2$ includes the two normalizations, the two mesh densities
and the parity factor. The rate of the error is strictly below $D_*$.

\subsection{A common deformation for all positive odd frequencies}
We apply \eqref{slice-paired} to \eqref{slice-approx}. For each $k$
we replace $\chi$ in $J_k(g)$ by the indicator of $[-0.39,0.39]$.
By \eqref{mesh-rate} the resulting error has rate at most $0.112$,
uniformly in $k$. Thus the domain of integration is the box
\[
                     \mathcal Q=J^2\times[-0.39,0.39].
\]
The phase in the interior strips is
\eqref{slice-phase}, with multiplier
\[
       \sin\frac{\pi(dk-2U)}p
       \exp\{R[(\lambda_N-\lambda)(x)+(\lambda_N-\lambda)(y)]\}.
\]
The exponential in the multiplier is $1+O(R^{-1})$ with derivatives on
compact subsets. All sine factors are bounded on the compact paths,
independently of $k$.

Use real parameters $(\xi,\eta,s)$ on $\mathcal Q$. First move the
imaginary parts of $(x,y,U)$ from zero to
\[
                       (h(s),-h(s),0),
\]
where $h$ is smooth and odd, zero up to $s=0.385$ for $s\ge0$, takes
values in $[0,b_0]$ on the positive half, and equals $b_0$ at $0.39$.
At each $s$ move both inner intervals simultaneously by the~\cite{WY} homotopy
$(x,y)=(\xi+\sqrt{-1}\theta h(s),\eta-\sqrt{-1}\theta h(s))$, $0\le\theta\le1$.
The faces at $s=\pm0.39$ contribute nothing to this first homotopy
because $\dd U=0$ there. On an inner endpoint face
the real rate before translation is below $0.162$. With both heights
at $\pm b_0$ of the prescribed signs and $|s|\ge0.385$ it is at most
$0.112$. Convexity in the displacements bounds the intermediate rates.
The two new outer faces $s=\pm0.39$ also have rate at most $0.112$.

Write $v_*=\im x_*$, $w_*=\im y_*$. In the second step interpolate
the three heights linearly to
\begin{equation}\label{slice-path}
                    (v_*+\kappa(s-s_*),\, w_*,\,B)
\end{equation}
for a sufficiently small fixed $\kappa>0$.
For $k=1$, at $\kappa=0$ the real part at these terminal heights
is independent of $s$ by $v_*-w_*=2\beta B$. In the two inner real
variables it is strictly concave and has its maximum $D_*$ at
$(\re x_*,\re y_*)$. For the tilt, define
\[
             M(v)=\max_{\xi\in J}\{H_0(\xi,v)-\pi B\xi\}.
\]
This maximum stays strictly interior near $v_*$ and varies smoothly
by strict concavity. By \eqref{slice-crit},
$M'(v_*)=\arg(2\sin\pi x_*)=\pi s_*$. After maximizing in both inner
variables the change at \eqref{slice-path} is therefore
\[
 M(v_*+\kappa(s-s_*))-M(v_*)-\pi s\kappa(s-s_*)
 =-\pi\kappa(s-s_*)^2+O(\kappa^2(s-s_*)^2).
\]
The constant is uniform on the interval. Thus the maximum is unique
and interior. Its real Hessian on the path is negative definite by
the Schur complement, since the second derivative after maximization
is $-2\pi\kappa+O(\kappa^2)$.

For fixed real parameters, the real part of the quadratic terms in
\eqref{slice-phase} is affine in all three heights jointly.
The two remaining terms are convex in their heights. Hence on the
straight homotopy the rates on the boundary are bounded by those at
its ends, both strictly below $D_*$. Stokes' theorem justifies the
deformation~\cite{Ohtsuki2018,WY}. For $k\ge3$ the change from the first phase is
$-2\pi(k-1)\im U/p$ in real part. It is nonpositive everywhere and
strictly negative on the terminal box, uniformly for $k\ge3$.
In particular there is a common gap for all higher modes.

\subsection{Summation and the coefficient}
In the original smooth integral \eqref{slice-J} integration by parts
against $\exp(2\pi\sqrt{-1} R k U/p)$ bounds $J_k(g)$ by
$C_n k^{-n}\exp(C_0R)$ for each $n$ with $C_0$ independent of $n$.
Indeed every derivative of fixed order $j$ of the remaining factors
costs at most $O(R^j)$ times the same crude exponential bound, by the
real integrals for $F_R$. Interpolate the uniform estimate of rate
$D_*-\eta$ with the bound of rate $C_0$ and decay $k^{-n}$~\cite{Ohtsuki2018,CZTwistIII}.
For a fixed sufficiently small interpolation weight $\delta>0$,
the resulting rate is at most $D_*-\eta/2$, and $n\delta>1$
makes the bound summable.
For $k=1$ the path \eqref{slice-path} is affine with complex Jacobian
one. Rescale in three real directions by $\sqrt R$ about the strict
interior maximum~\cite{Ohtsuki52,Ohtsuki2018}. Negative definiteness of the real Hessian gives
Gaussian domination on the rescaled domain and compactness gives
an exponential gap away from the maximum. The Gaussian integral is
$(2\pi)^{3/2}$ times the inverse square root of the determinant of
the negative complex Hessian, with the branch obtained from real
positive definite matrices. The sine is nonzero since $B>0$. We obtain
\begin{equation}\label{slice-asymp}
 \begin{split}
 |\RT_r(W[-5,-p/q])|&=\mathcal K\,e^{RD_*}(1+o(1)),\\
 \mathcal K&=\sqrt{2/p}\,(2\pi)^{3/2}
 \frac{|\sin(\pi(d-2U_*)/p)|}
      {\sqrt{|\det\Phi_1''(x_*,y_*,U_*)|}} .
 \end{split}
\end{equation}
There is only one leading positive frequency. In particular no
assumption on a residue class of $r$ occurs.

\section{The two small critical values and the Weeks manifold}\label{weeks-app}

By \eqref{slice-symmetry}, the remaining cases $(p,m)=(1,3)$
and $(5,1)$ reduce to $q=-1$ and $q=2$, respectively. In each
case $D_*<0.162$. To improve \eqref{slice-approx} we retain both
endpoints of the summation interval. We now put
\begin{gather*}
 l=-0.01,\quad a_0=0.63,\quad c=0.39,\quad
 b_0=\operatorname{arsinh}(1/2)/\pi,\\
 F_R(U)=\int_l^{a_0}W_R(x)e^{\pi\sqrt{-1} RUx}\dd x .
\end{gather*}
Continue $W_R=\exp(R\lambda_N)$ to the left by the relation
\[
 W_R(z)=2\sin\pi\left(z+\frac{1}{2R}\right)W_R(z+1/R).
\]
By \eqref{sh1} its exponential rate at $\xi+\sqrt{-1} v$ is bounded
above by $H(\xi,v)=\rate(\xi+\sqrt{-1} v)$. For $0<\xi<1$ we have
$H(\xi,v)=\re\lambda(\xi+\sqrt{-1} v)$. Furthermore,
\begin{align*}
 H(0,v)&=\pi|v|/2,\qquad H(-\xi,v)=\pi|v|-H(\xi,v),\\
 \partial_1 H(\xi,v)&=-\log|2\sin\pi(\xi+\sqrt{-1} v)|
\end{align*}
where the derivative exists. On the half-integral mesh
$Rz\in\Z+1/2$ all negative nodes in this range are exact zeros
by the recurrence. On the shifted mesh the formula
$g_a=(-1)^{a-N}W_R(x-1)/(2\sqrt R)$ remains exact down to
$x-1=-0.37$ by backward iteration starting at $a=N$.

The bounds below use the values of $\Lambda$ given in
Section~\ref{elementary}. Whenever \eqref{sh1} is used on a
compact path, we take its arbitrary positive error smaller than
the strict gap in the corresponding inequality.

\subsection{The mesh estimate at the two endpoints}
Keep parity in \eqref{slice-triangle} and replace the triangle by
$J^2$, $(1+K)\times J$ and $J\times(1+K)$, with
$J=(0,0.63]$, $K=(-0.37,0.63]$. The error has rate below $0.08$.
Indeed, if both coordinates exceed $0.63$ and are below one,
both rates are negative. For $x\ge1$ and $0.63<y\le5/6$
the sum is below $0.162-0.086$. For $y>5/6$,
$x-1\le1-y\le1/6$ gives a nonpositive sum by reflection and
monotonicity. Exchange the variables, or use the same argument
with $x-1$ and $y$ interchanged for $x>1.63$. Extra nodes in the
shifted rectangle have $x+y\ge2$ by the mesh. Thus
$x-1,y\in[0.37,0.63]$ with sum at least one, where monotonicity and
reflection again give a nonpositive rate.

For a mesh sum of $W_R(z)\exp(\pi\sqrt{-1} R\gamma z)$ normalize the
real frequency to $|\gamma|\le1$. Use the residue kernel of
Section~\ref{slice-analysis} with ends midway between nodes.
Extend the unshifted mesh to $-d$ by its exact zeros and take
$d=0.37$ for the shifted mesh. The upper path has successive vertices
\[
 -d,\quad -d+\sqrt{-1} b,\quad \sqrt{-1} b,\quad \sqrt{-1} b_0,\quad 0.63+\sqrt{-1} b_0,\quad 0.63,
\]
and the lower path is its reflection. With decay
$\exp(-\pi R\nu|\im z|)$, $\nu\ge0$, the bounds on the negative
and positive horizontal segments, imaginary axis, left and right
ends are respectively
\begin{align*}
 &\pi(1-\nu)b-\min(\pi b/2,\Lambda(d)),\quad \pi(1/2-\nu)b_0,\quad
 \max_{b\le v\le b_0}\pi(1/2-\nu)v,\\
 &-\Lambda(d)+\pi(1-\nu)_+ b,\qquad\Lambda(0.63).
\end{align*}
Indeed $H(\xi,b)$ is concave for $0<\xi<0.5$, $H(d,b)\ge\Lambda(d)$,
$H(0.63,b)\le\Lambda(0.63)$, and $H(\xi,b_0)$ decreases on $[0,1]$.
For $\nu\le1$ the left vertical bound is dominated by the first
horizontal bound. For $\nu>1$ it equals $-\Lambda(d)$. Inserting
$0.15317<b_0<0.15318$ gives the following strict inequalities,
which allow endpoint perturbations of order $1/R$.
\[
\begin{array}{cccc}\toprule
d&b&\nu\text{ at least}&\text{rate below}\\\midrule
 0.04\text{ or }0.37&0.055&0.61&-0.018\\
 0.04\text{ or }0.37&0.04&0.385&0.056\\
 0.01&0.012&0.385&0.056\\
 0.01&0.04&1.61&-0.037\\\bottomrule
\end{array}
\]
For $\gamma\ge0$ the kernel gives $\nu=\gamma,2-\gamma$ above
and below. Conjugation handles $\gamma<0$. Thus $P(U)$ has rate
at most $0.112$ when $0.385\le |U|\le0.5$. When $|U|\le c$, the shifted
rectangles and the alternating term of $J^2$ have one frequency
at least $0.61$ in modulus and total rate below $0.144$.
For the remaining term take $d=0.01$. Subtract the integral without
the kernel on the upper path, including both ends, leaving
frequencies $2\pm\gamma\ge1.61$ in absolute value. By the last row
the error in replacing each mesh sum by $RF_R(\gamma)$ has rate
below $-0.037$. In passing to the fixed endpoints $l,a_0$ the
short real segments have rates $\Lambda(l)<-0.0376$ and
$\Lambda(a_0)<-0.086$. Including parity and both mesh factors gives
\[
 P(U)=\tfrac R2F_R(U)F_R(-U)+O(e^{0.146R})\qquad (|U|\le c).
\]

We now use the even cutoff of Section~\ref{slice-analysis}
in \eqref{slice-paired}. The third row of the table, applied to
the two unshifted integrals on the collars $0.385\le|s|\le c$,
allows us to replace the cutoff by the indicator of $[-c,c]$
with error of rate at most $0.112$, uniformly in $k$.

For $k\ge3$ deform the resulting $U$ interval to height $0.16$,
retaining the two vertical segments at $\pm c$. If $U=s+\sqrt{-1} b$,
$\re x=\xi$ and $\re y=\eta$, the change in the real part of
the phase for fixed $x,y$ is
\begin{equation}\label{higher-change}
 -\pi b(\xi-\eta+2k/p-2\beta s).
\end{equation}
Since $l\le\xi,\eta\le a_0$ and $|s|\le c$, the expression in
parentheses has the lower bounds
\[
 \begin{cases}
    6-6c-0.64=3.02,& (p,m)=(1,3),\\
    6/5-2c/5-0.64=0.404,&(p,m)=(5,1).
 \end{cases}
\]
On the horizontal segment, keeping $x,y$ real gives the bound
$0.324-0.404\pi(0.16)<0.121$. On the vertical segments choose
the inner paths in the third row of the table with signs
prescribed by $s$. The change in the real part remains
nonpositive, so their rate is at most $0.112$.
For summability we interpolate these uniform bounds with those
obtained by integrating by parts in the original smooth integral,
as in Section~\ref{slice-analysis}. It remains to consider $k=1$.
The interpolation weight can be taken sufficiently small that the
sum of the errors, including the powers of $R$, is $O(e^{0.148R})$.
Since $d=0$ for $p=1$ and $d=2$ for $p=5$, we obtain
\begin{equation}\label{small-main}
\begin{split}
 |\RT_r(M)|={}&\sqrt{\frac2p}\,R^{3/2}
 \left|\int_{-c}^{c}\sin\frac{\pi(d-2U)}p F_R(U)F_R(-U)
 e^{\pi\sqrt{-1}R(2U/p-\beta U^2)}\dd U\right|\\
 &\quad+O(e^{0.148R}).
\end{split}
\end{equation}
For $x=\xi+\sqrt{-1}v$, $y=\eta+\sqrt{-1}w$ and
$U=s+\sqrt{-1}b$, the real exponent of the first frequency is
bounded, up to an arbitrarily small error, by
\begin{equation}\label{weeks-rate}
 H(\xi,v)-\pi b\xi-\pi s v+H(\eta,w)+\pi b\eta+\pi s w
                         -2\pi b(1/p-\beta s).
\end{equation}

\subsection{The filling with \texorpdfstring{$(p,m)=(1,3)$}{(p,m)=(1,3)}}\label{pm13}

Here $\alpha=1$, $\beta=3$. We first locate the critical point
by the fixed point equation
\[
 U=T(U):=\frac{2+X(U)-X(-U)}6 .
\]
Set
\[
 x_0=0.06589+0.11846\sqrt{-1},\qquad
 y_0=0.08405-0.15756\sqrt{-1},\qquad U_0=\frac{2+x_0-y_0}6 .
\]
The exponential series of Section~\ref{elementary} gives
\begin{align*}
 |\sin\pi x_0-e^{\pi\sqrt{-1}U_0}/2|&<0.000011,\\
 |\sin\pi y_0-e^{-\pi\sqrt{-1}U_0}/2|&<0.000017 .
\end{align*}
For $|U-U_0|\le0.00001$ both arguments of the inverse sines
have modulus less than $0.58$, whence $|X'(\pm U)|<0.75$.
Also $|(\arcsin z)'|/\pi<0.4$ for $|z|\le0.6$. It follows that
$|T(U_0)-U_0|<0.000003$ and $|T'|<1/4$. The closed disk maps
into itself. Its fixed point satisfies \eqref{slice-crit}, and
\[
 |x_*-x_0|,\ |y_*-y_0|<0.00002,\qquad
 0.33029<s_*<0.33032,\quad 0.04599<B<0.04602 .
\]
Using the disk for $U_*$ and the two bounds for $x_*,y_*$ in
\eqref{weeks-series} and \eqref{series-bound}, we obtain
\begin{align*}
 0.2008&<\re\lambda(x_*)<0.2013,\\
 0.2413&<\re\lambda(y_*)<0.2418,\\
 0.2863&<6\pi s_*B<0.2865 .
\end{align*}
Thus $0.155<D_*=\re(\lambda(x_*)+\lambda(y_*))-6\pi s_*B<0.157$.

Put $v_*=\im x_*$ and $v_y=-\im y_*$. We translate $[-c,c]$ to
height $B$, keeping both vertical sides. At $U=s+\sqrt{-1}B$
translate the $x$ and $y$ intervals to the heights
\[
      h=v_*+\kappa(s-s_*),\qquad -v_y,
\]
respectively, joining the endpoints vertically. Take $\kappa>0$
so small that $0.118<h<0.119$ throughout. We have
$b_0<v_y<0.158$.

We check first that neither the extended intervals nor the vertical
segments change the interior maximum. For $l\le u\le0$,
\begin{align*}
 2|\sin\pi(u+\sqrt{-1}v)|&<0.775<e^{-\pi B}
                                    && (|v|\le0.12),\\
 2|\sin\pi(u+\sqrt{-1}w)|&<1.036<e^{\pi B}
                                    && (|w|\le0.158).
\end{align*}
Consequently $H(\xi,v)-\pi B\xi$ and $H(\eta,w)+\pi B\eta$
increase up to zero on this interval. At zero the respective
contributions, including the terms involving $s$, are
$\pi(1/2-s)v$ and $\pi(1/2-s)|w|$ for $v\ge0$, $w\le0$.
Hence the left vertical segments are dominated by the horizontal
segments at zero. On $[1/2,0.63]$ both horizontal contributions
decrease, since $2\sin(0.63\pi)>e^{\pi B}$.
The right vertical segments have individual bounds
$\Lambda(0.63)+0.63\pi B<0.006$ for $s\ge0$.
For $s<0$ add at most $\pi|s|h$ and $\pi|s|v_y$, respectively.
These bounds are smaller than the corresponding horizontal
values at zero.

On $(0,1/2)$ we can therefore maximize by strict concavity.
At $\kappa=0$ the maximizing pair is $(\re x_*,\re y_*)$ and
$v_*+v_y=6B$ cancels the linear term in $s$. For $\kappa>0$
the calculation following \eqref{slice-path} gives the change
$-\pi\kappa(s-s_*)^2+O(\kappa^2(s-s_*)^2)$. This proves the strict
maximum and negative definiteness of the real Hessian.

It remains to estimate the two vertical sides of the $U$ contour.
At $s=-c$ take the paths in the third row of the mesh estimate.
By \eqref{higher-change} with $k=1$ the rate cannot increase,
since $2+6c-0.64>0$. At $s=c$ keep the inner paths just chosen
at $b=B$. For fixed points on them the bound \eqref{weeks-rate}
is affine in $b$. The case $b=B$ has already been treated.
At $b=0$, for $0\le\xi\le1/2$ convexity in the height gives
\[
 H(\xi,h)-\pi c h
 \le (1-h/b_0)\,0.162+\pi(1/2-c)h<0.079 .
\]
Since $v_y>b_0$, $H(\eta,v_y)$ decreases for $\eta\ge0$
up to $a_0$. For $l\le\eta\le0$, $\partial_1 H(\eta,w)>-0.06$
for $|w|\le v_y$. Thus the second contribution is bounded by
$\pi(1/2-c)v_y+0.0006<0.056$, including its left vertical
segment. The first left segment is bounded by $\pi(1/2-c)h$.
The parts beyond $1/2$ and the right segments have nonpositive
rates. This gives a total bound below $0.135$ at $b=0$.
It follows from \eqref{small-main} and the Gaussian calculation
of Section~\ref{slice-analysis} that \eqref{slice-asymp} holds
for $(p,m)=(1,3)$.

\subsection{The critical point for the Weeks manifold}\label{weeks-saddle}
For the rest of the proof $(p,q)=(5,2)$ and $\alpha=\beta=1/5$.
Let $\rho$ and $\tau$ be
the real root and the lower half-plane root of $z^3-z-1=0$,
respectively. Set
\begin{align*}
 a&=\tau^2-\tau-1,\quad d'=(-\tau-\sqrt{\tau^2-4})/2,\quad
 u=ad',\quad v=a/d',\\
 x_*&=\frac{\log u}{2\pi\sqrt{-1}},\qquad y_*=\frac{\log v}{2\pi\sqrt{-1}},
 \qquad U_*=1+\tfrac52(x_*-y_*)
\end{align*}
with principal branches. Write $U_*=s_*+\sqrt{-1} B$, $v_*=\im x_*$,
$v_y=-\im y_*$. Substitution into the cubic gives
$1.3247179572<\rho<1.3247179573$. Use
$\tau=-\rho/2-\sqrt{-1}\sqrt{1/\rho-\rho^2/4}$. The principal square root of
$z=\tau^2-4$ has real and imaginary parts $\sqrt{(|z|\pm\re z)/2}$,
both positive. Substitution gives $0.237<\re d'<0.238$ and
$-0.709<\im d'<-0.707$.
For the logarithms use the bounds of Section~\ref{elementary}.
More precisely, applying the formulas for $u,v$ to the above
interval for $\rho$ and using
$\re x_*=\arg u/(2\pi)$, $\im x_*=-\log|u|/(2\pi)$, and similarly
for $y_*$, gives
\[
\begin{array}{ccc}
\toprule
 &\text{lower bound}&\text{upper bound}\\\midrule
 \re x_*&0.07737985&0.07737986\\
 v_*&0.00176698&0.00176699\\
 \re y_*&0.47453040&0.47453041\\
 v_y&0.09127558&0.09127559\\
 s_*&0.00712&0.00713\\
 B&0.23260&0.23261\\
\bottomrule
\end{array}
\]
Put $L=d'+1/d'=-\tau$. Reduction modulo $\tau^3-\tau-1$ gives
$a+a^{-1}=L-1$ and $a-a^{-1}=-L^4+3L^2-1$. Hence
\[
 (d')^5=2-u-u^{-1},\qquad (d')^{-5}=2-v-v^{-1}.
\]
We check the logarithms before taking square roots. By the bounds
on $\re x_*$ and $\re y_*$,
\[
 -\pi<-0.79434\pi<\arg u-\arg v
     =2\pi(\re x_*-\re y_*)<-0.79426\pi<0 .
\]
Thus $\log u-\log v=\log(u/v)$ on the principal branch.
Since $u/v=(d')^2$ and the displayed choice of the radical gives
$\re d'>0$, $\im d'<0$, we have
\[
 d'=\exp\left(\frac{\log u-\log v}{2}\right)
      =e^{\pi\sqrt{-1}(x_*-y_*)},\qquad
 (d')^5=e^{2\pi\sqrt{-1} U_*}.
\]
The two squared equations now imply
\[
 2\sin\pi x_*=e^{\pi\sqrt{-1} U_*},\qquad
 2\sin\pi y_*=e^{-\pi\sqrt{-1} U_*},
\]
since all four quantities have positive real part. These are
the first two equations in \eqref{slice-crit}, and the third
follows from the definition of $U_*$. The uniqueness in
Proposition~\ref{slice-sad} identifies this point with the
geometric critical point.

At the critical point, \eqref{slice-crit} gives
\[
 D_*=\re\left(\lambda(x_*)+\lambda(y_*)+
                    \pi\sqrt{-1}U_*^2/5\right).
\]
For $z=\xi+\sqrt{-1}v$ the real part of the first term in
\eqref{weeks-series} is $\xi(1-\log(2\pi|z|))+v\arg z$.
Use the four terms specified in Section~\ref{elementary} and
\eqref{series-bound}. The moduli of $x_*,y_*$ are less than
$0.078$ and $0.4833$, respectively. The two remainders are at
most $3\cdot10^{-14}$ and $0.00001595$. Substitution gives
\begin{align*}
 0.1334565&<\re\lambda(x_*)<0.1334567,\\
 0.0186502&<\re\lambda(y_*)<0.0186823,\\
 0.0020822&<2\pi s_*B/5<0.0020824 .
\end{align*}
In particular,
\begin{equation}\label{weeks-gap}
     0.148<0.15002<D_*<0.15006 .
\end{equation}
The inequalities here only require the four-term bounds. For
comparison, retaining the original interval for $\rho$ and taking
ten terms in \eqref{weeks-series} gives
$0.15003653<D_*<0.15003654$, with
$\zeta(2j)/\pi^{2j}$ obtained by series division of $z\cot z$.

\subsection{The contour for the Weeks manifold}
In \eqref{weeks-rate} the last term is $-2\pi b(1-s)/5$.
Let $M_b(v)=\max_{l\le\xi\le a_0}(H(\xi,v)-\pi b\xi)$.
The function $b\mapsto M_b(0)$ is convex. On $[0,B]$ the maximizing
point satisfies $2\sin\pi\xi=e^{-\pi b}$ with $0<\xi<1/2$.
Indeed the negative interval contributes at most $0.01\pi B$ and
the interval beyond $1/2$ contributes at most zero. Hence
\[
 M_{b_0}(0)=\Lambda(0.1)-0.1\pi b_0,\qquad
 M_B(0)\ge\Lambda(0.075)-0.075\pi B>0.076 .
\]
For $|v|\le0.003$ the derivative $\partial_1 H$ gives a unique maximizer
$\xi(v)\in(0.07,0.08)$ at $b=B$, satisfying
$\sin^2\pi\xi(v)+\sinh^2\pi v=e^{-2\pi B}/4$.
The derivative remains negative on $[0.5,0.63]$ after subtracting
$\pi B$. Differentiation at the critical point and harmonicity yield
\[
 0<M_B''(v)=\pi\frac{\cos^2\pi\xi(v)+\sinh^2\pi v}
                     {\sin\pi\xi(v)\cos\pi\xi(v)}<5\pi .
\]
Thus $M_B(v)\ge M_B(0)$ by evenness.

Split the real $U$ interval at zero. On the side
$\epsilon=\sgn s$ take the following successive paths in $y$.
Raise each corresponding $U$ interval to the height in its row,
retaining both vertical sides. This is Cauchy's theorem with fixed
inner endpoints.
\[
\begin{array}{clc}\toprule &\text{successive vertices in }y&\im U\\\midrule
 P_\epsilon& l,\ l-\sqrt{-1}\epsilon v_y,\ 1/2-\sqrt{-1}\epsilon v_y&B\\
 Q_\epsilon&1/2-\sqrt{-1}\epsilon v_y,\ 0.55-\sqrt{-1}\epsilon v_y&b_0\\
 T_\epsilon&0.55-\sqrt{-1}\epsilon v_y,\ 0.55,\ a_0&0\\\bottomrule
\end{array}
\]
For $P_\epsilon$ at $b=B$ translate $x$ to height
$v(s)=\sgn(s)\min(\kappa|s|,0.003)$ with $\kappa=v_*/s_*<1/4$
and join its ends vertically. Its maximum contribution
$M_B(v(s))-\pi s v(s)>0.072$ dominates both vertical ends,
since the left one is bounded by $0.003\pi/2$ by increasing $\xi$
to zero, and the right one by $\Lambda(0.63)$.
On the horizontal $y$ segment $Y_B(\eta)=H(\eta,v_y)+\pi B\eta$
increases on $[l,0]$ and is strictly concave up to $1/2$ on
$[0,1/2]$, attaining its maximum at $\re y_*$. On the left vertical
segment increase $\eta$ to zero, using
$2|\sin\pi(0.01+\sqrt{-1} v_y)|<1$, then maximize
$\pi(1/2-|s|)|w|$ at $v_y$. This is bounded by the horizontal
value at $\eta=0$.

After both maximizations the dependence on $s$ up to an additive
constant is
\[
 f(s)=M_B(v(s))-\pi s v(s)+2\pi Bs/5-\pi|s|v_y .
\]
Before the positive bend $f''=\kappa^2 M_B''-2\pi\kappa<0$,
with $f'(s_*)=0$ since $M_B'(v_*)=\pi s_*$ and $v_*+v_y=2B/5$.
Past the bend the slope is $\pi(v_*-0.003)<0$.
For $s>0$, $f(-s)=f(s)-4\pi Bs/5$, proving the strict global
maximum on these pieces.

For $Q_\epsilon$ and $T_\epsilon$ keep $x$ real. On $Q_\epsilon$ we have
\[
 2b_0/5<v_y,\qquad
 \partial_1 H(\eta,v_y)+\pi b_0\le-\log(2\sin(0.55\pi))+\pi b_0<0 .
\]
The maximum at $s=0$, $\eta=1/2$ is $\Lambda(0.1)<0.148$.
On $T_\epsilon$ use $sw\le0$ and $H(0.55,w)\le\Lambda(0.55)$
to get $\Lambda(1/6)+\Lambda(0.55)<0.128$.

At $s=\pm c$ choose the $x$ path separately, with the same
endpoints. Use the third row of the mesh table with the corresponding
sign. Its contribution is at most $0.056+0.01\pi b$.
For fixed $y$ the remaining bound is affine in $b$, so it suffices
to check the ends. At $b=B$ compare $P_\epsilon$ with its horizontal
piece at $s=0$ and the same $\eta$, first increasing $\eta$ to zero
for the left vertical part as above. The difference is at most
\[
 0.056+0.01\pi B+\pi c(2B/5-v_y)-M_B(0)<0.
\]
At $b=b_0$ on $Q_\epsilon$ the same comparison uses
$0.056+0.01\pi b_0<M_{b_0}(0)$.
At $b=0$ on either row the bound is
$0.056+\max_{[0,0.55]}H(\eta,v_y)-\pi cv_y<0.143$.
Indeed the maximum is at the first root $\eta_0$ of
$\sin^2\pi \eta_0+\sinh^2\pi v_y=1/4$, with $\eta_0>0.13$.
For $0<v\le v_y$ one has
$H_v(\eta_0,v)=\arctan(\cot(\pi \eta_0)\tanh(\pi v))<2.4\pi v$,
giving $H(\eta_0,v_y)<0.162+1.2\pi(0.092)^2<0.194$.

At $s=0$ the two vertical $U$ sides have opposite orientations.
For $b_0\le b\le B$ the difference of $P_+$ and $P_-$ is homologous
with fixed ends to a vertical segment at $\eta=1/2$.
For $0\le b\le b_0$ the same cancellation for the sums of $P$
and $Q$ gives a vertical segment at $\eta=0.55$. Use real $x$.
In the first case the bound $M_b(0)+0.1\pi b$ is convex and is
strictly below $D_*$ at both ends. At $b=b_0$ it is
$\Lambda(0.1)$, and at $b=B$ it is bounded by the maximum on
$P_+$ at $s=0$, strictly less than the value at $s_*$ since
$f(0)<f(s_*)$.
In the second case the bound $M_b(0)+\Lambda(0.55)+0.15\pi b$
is convex with endpoint bounds $0.128$ and
$\Lambda(0.1)+\Lambda(0.55)+0.05\pi b_0<0.138$.

This proves strict dominance of the geometric critical point.
Near it the path is $(\xi+\sqrt{-1}\kappa s,\eta-\sqrt{-1} v_y,s+\sqrt{-1} B)$ with
determinant one. The negative second derivative in $\xi$ and
the negative definite diagonal Hessian in $(\eta,s)$ after maximization
give a negative definite real Hessian by the Schur complement.
The saddle lies inside both open strips. \eqref{P} and
Gaussian rescaling therefore give \eqref{slice-asymp} for this
pair as well. The sine is nonzero since $B>0$.

\begin{proof}[Proof of Theorem~\ref{slice}]
Propositions~\ref{slice-sad} and~\ref{slice-volume} give a smooth
hyperbolic filling and $2\pi D_*=\Vol(M)$ in the stated range.
Proposition~\ref{slice-exceptions} excludes all other primitive
slopes. By Section~\ref{slice-analysis} and the two calculations
above, \eqref{slice-asymp} holds in every case, after applying
\eqref{slice-symmetry} if necessary. As $R=r/2$,
\[
 \frac{4\pi}{r}\log|\RT_r(M)|
   =2\pi D_*+\frac{4\pi}{r}\log\mathcal K+o(r^{-1}).
\]
This proves \eqref{leading} and \eqref{CYlimit} by \eqref{tv}.
\end{proof}

\end{document}